\documentclass[a4paper,UKenglish,cleveref, autoref,thm-restate,nolineno]{socg-lipics-v2021}
\pdfoutput=1 %uncomment to ensure pdflatex processing (mandatatory e.g. to submit to arXiv)
\hideLIPIcs  %uncomment to remove references to LIPIcs series (logo, DOI, ...), e.g. when preparing a pre-final version to be uploaded to arXiv or another public repository

\title{Vietoris-Rips complexes on distorted distances} 

\titlerunning{} %TODO optional, please use if title is longer than one line

\author{Mihyun Kang}{Institute of Discrete Mathematics, Graz University of Technology, Austria}{kang@math.tugraz.at}{https://orcid.org/0000-0001-8729-2779}{}

\author{Michael Kerber}{Institute of Geometry, Graz University of Technology, Austria}{kerber@tugraz.at}{https://orcid.org/0000-0002-8030-9299}{}

\author{Bria Razanaparany}{Institute of Geometry, Graz University of Technology, Austria}{bria.razanaparany@tugraz.at}{https://orcid.org/0009-0000-0880-1660}{}

\author{Ronen Wdowinski}{Institute of Discrete Mathematics, Graz University of Technology, Austria}{wdowinski@math.tugraz.at}{}{}

\authorrunning{Kang, Kerber, Razanaparany and Wdowinski} %TODO mandatory. First: Use abbreviated first/middle names. Second (only in severe cases): Use first author plus 'et al.'

\Copyright{Kang, Kerber, Razanaparany and Wdowinski} %TODO mandatory, please use full first names. LIPIcs license is "CC-BY";  http://creativecommons.org/licenses/by/3.0/

\ccsdesc[500]{Mathematics of computing~Topology}

\keywords{Persistent homology, Stochastic topology, Metric distortion} %TODO mandatory; please add comma-separated list of keywords

\category{} %optional, e.g. invited paper

\relatedversion{} %optional, e.g. full version hosted on arXiv, HAL, or other respository/website
\funding{The first and fourth authors were supported in part by the Austrian Science Fund (FWF) [10.55776/F1002]. 
The first, second and third authors were funded in whole or in part by the Austrian Science Fund (FWF) [10.55776/DOC183]. For open access purposes, the authors have applied a CC BY public copyright license to any author accepted
manuscript version arising from this submission.}
\acknowledgements{}%optional

\EventEditors{John Q. Open and Joan R. Access}
\EventNoEds{2}
\EventLongTitle{42nd Conference on Very Important Topics (CVIT 2016)}
\EventShortTitle{}
\EventAcronym{CVIT}
\EventYear{2016}
\EventDate{December 24-27, 2016}
\EventLocation{Little Whinging, United Kingdom}
\EventLogo{}
\SeriesVolume{42}
\ArticleNo{23}
\usepackage{tikz-cd}
\usetikzlibrary{arrows}
\usetikzlibrary{arrows.meta,positioning}
\newcommand{\Prob}{\mathbb{P}}
\newcommand{\Var}{\mathrm{Var}}

\newcommand{\Exp}{\mathbb{E}}
\newcommand{\VR}{\mathrm{VR}}
\newcommand{\Cech}{\mathrm{\check{C}}}
\newcommand{\G}{\mathrm{G}}
\newcommand{\X}{\mathrm{X}}
\newcommand{\U}{\mathrm{U}}

\begin{document}

\maketitle

\begin{abstract}
  We introduce and analyze a simple distortion model
  where the distances $\delta$ between any pair of points is
  independently replaced with a value in $[(1-\sigma)\delta,(1+\sigma)\delta]$,
  with fixed $\sigma\in[0,1]$. We consider the Vietoris-Rips filtration
  of the distorted distances and analyze the thresholds for connectivity,
  the appearance and disappearance of the first $\mathbb{Z}_2$-homology group,
  and the length of a maximal
  persistent $1$-cycle for a Poisson point process as input.
  Our results suggest that for $\sigma<1$, the filtration typically behaves like
  a geometric filtration, while for $\sigma=1$, it yields the same
  asymptotic thresholds as a (geometry-free) Erd\H{o}s-R\'enyi filtration.
\end{abstract}

\section{Introduction}
Data is often represented as a \emph{dissimilarity matrix}, whose entries
capture the pairwise (dis)similarity between objects.
A common example is point clouds, where the matrix entries correspond
to the pairwise distances of the points, but such data also naturally
arises in complex networks and neural correlation structures~\cite{horak2009_persistent, Carstens_et_al_2013_Pers_Collab_Net,GiustiEtAl_2015_Clique,
  sizemore_2018_cliques}.

One way to analyze such data is through the lens of topology: Using
Vietoris-Rips complexes, one constructs a nested sequence of simplicial
complexes representing the data across different scales. \emph{Persistent
homology}~\cite{Carlsson_2009_Top_data,Edelsbrunner_Harer_2010_comp_top}
captures how homological features appear and disappear across
different scales.

To distinguish relevant topological signal from noise in real data,
it is important to understand the expected behavior of \emph{null models},
that is, instances that are generated by a simple process not carrying
any relevant signal. The two major types of null models are:
\begin{description}
\item [Random geometric filtrations.] Here,
  the dissimilarity matrix is the distance
  matrix of $n$ points sampled uniformly in the $d$-dimensional unit cube.
  Variations include sampling points from a Poisson process, or replacing
  the cube with a flat torus~\cite{Penrose2003_rgg,Kahle2011_RandomGeomComp,bobrowski_et_al_2017_on_the_Vanishing,bobrowski2017_maximally}. 
\item [Erd\H{o}s-R\'enyi filtrations.] Here, the dissimilarity between two objects
  is simply a random value drawn independently and uniformly from $[0,1]$.
  The name comes from the fact that for every threshold $r\in [0,1]$, the
  Vietoris-Rips complex over that matrix is an Erd\H{o}s-R\'enyi clique complex
  with edge probability $r$~\cite{erdos1960_evolution,Kahle2009_Clique,Kahle2012_SharpVT,ababneh2024_maximal}. 
\end{description}

The substantial previous work on both types of models has shown differences
in the expected topological behaviors. For instance, the Erd\H{o}s-R\'enyi complex is expected to change from being disconnected to being connected at the threshold
$r\sim\frac{\log n}{n}$, whereas a random geometric complex undergoes this
phase transition at $r\sim\left(\frac{\log n}{n}\right)^{1/d}$ for points in $\mathbb{R}^d$, where $\log n$ is the natural logarithm~\cite{erdos1960_evolution,Penrose2003_rgg}.

\subparagraph{Contribution.}
We introduce and analyze a model that sits in between the geometric
and non-geometric null model (the latter being the Erd\H{o}s-R\'enyi model).
For that, we define a simple operator to modify a dissimilarity matrix $A=(a_{ij})$ as follows:
fix a real $\sigma\in [0,1]$, and replace every entry $a_{ij}$ with $i<j$
independently
with $a'_{ij}$ chosen uniformly at random from the interval $[(1-\sigma)a_{ij},(1+\sigma)a_{ij}]$. This gives rise to a modified dissimilarity matrix $A'$ (keeping
$0$ on the diagonal and making $A'$ symmetric below the diagonal). Note that
for $\sigma=0$ it holds that $A'=A$, while for $\sigma=1$ every $a_{ij}$ is replaced
with a value in $[0,2a_{ij}]$ uniformly at random.

\begin{figure}[tbph]

\begin{subfigure}{0.30\textwidth}
\centering 
\includegraphics[scale=0.28]{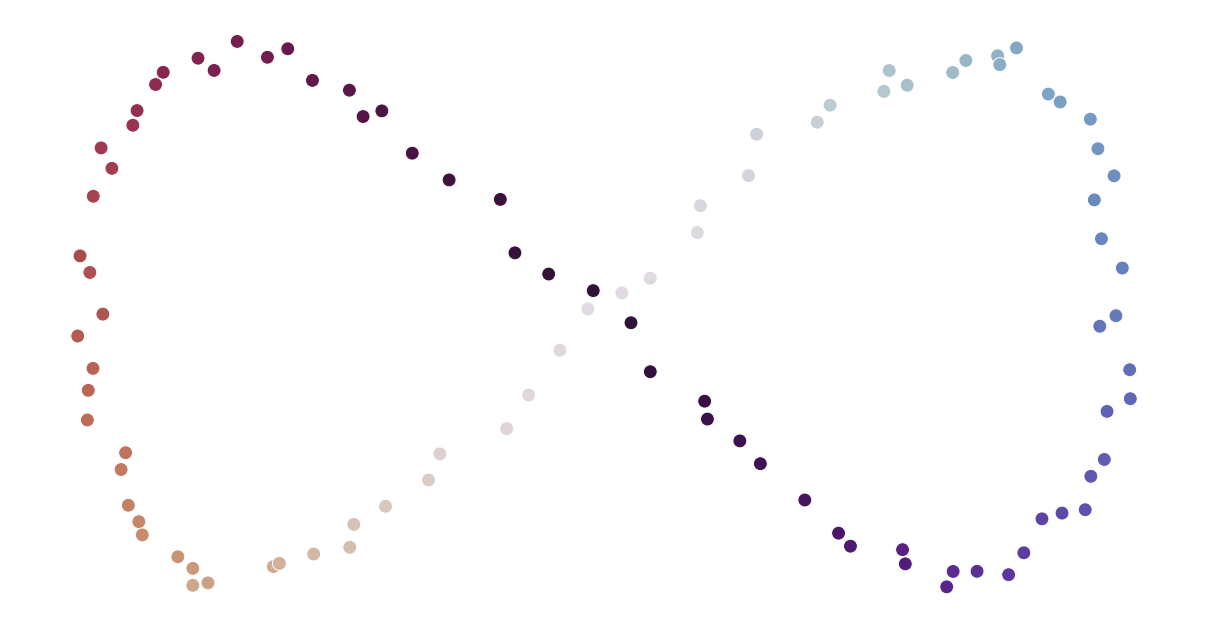}
$\sigma=0$

\end{subfigure}
\begin{subfigure}{0.31\textwidth}
\centering 
\includegraphics[scale=0.28]{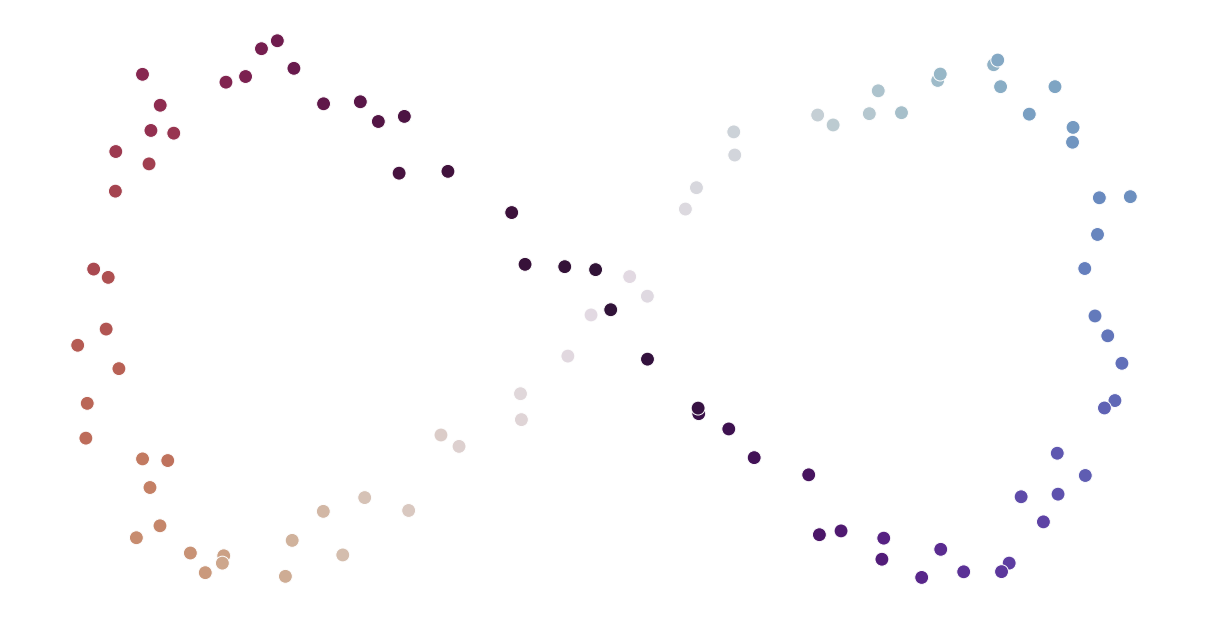}
$\sigma=0.3$

\end{subfigure}
\begin{subfigure}{0.31\textwidth}
\centering
\includegraphics[scale=0.28]{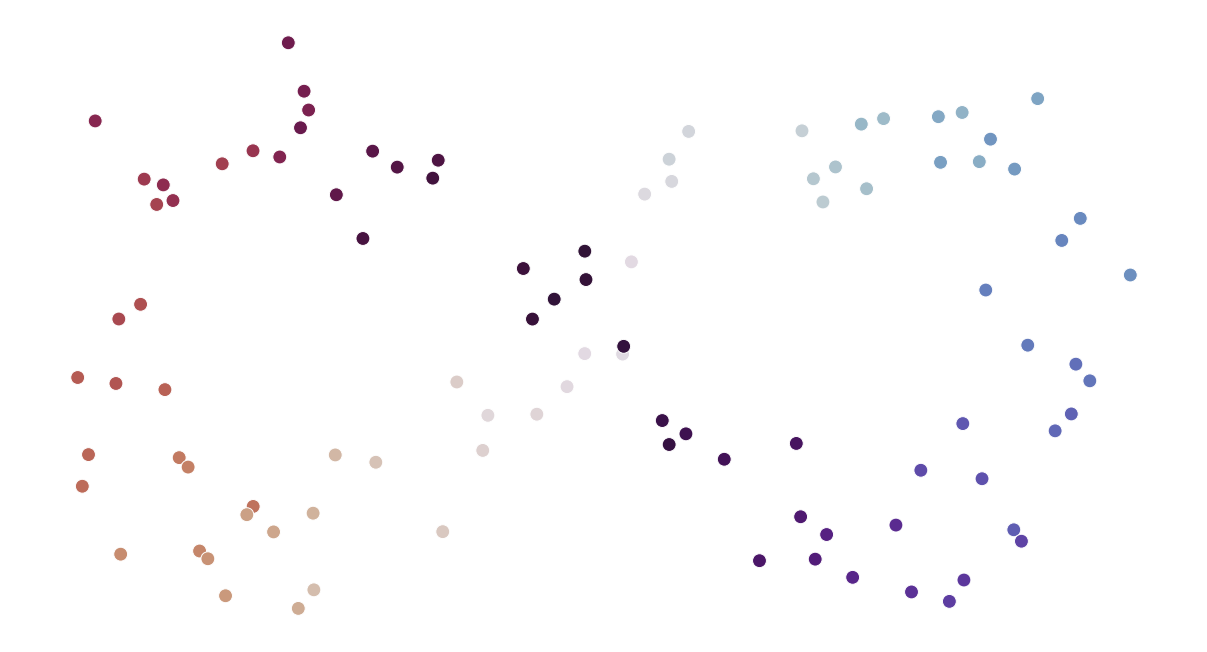} 
 $\sigma=1$
\end{subfigure}
\caption{We apply our distortion
  to the distance matrix of the point cloud on the left, and use multi-dimensional scaling (mds) to find an embedding of the points in the plane that best fits
  our distorted values. It is evident that the underlying geometry is still
  partially recovered even for $\sigma=1$. Note that in our analysis,
  we do \emph{not} analyze the point cloud obtained by mds but the distorted
  dissimilarity matrix~- the distorted point cloud is only displayed
  for illustration purposes.}
\label{fig:mds_illust}
\end{figure}

While the above can be applied to any dissimilarity matrix $A$, we focus on the case
when $A$ is a geometric null model,
specifically when $A$ is the distance matrix of a Poisson
sample on the $d$-dimensional torus with intensity $n$ (the latter meaning that the expected
number of points is $n$). Then the above distortion process can be interpreted
as distorting the geometry of the data, where the severity of the distortion
depends on $\sigma \in [0,1]$. Nevertheless, even for the extremal case $\sigma=1$,
the geometric information is partially preserved, as illustrated
in Figure~\ref{fig:mds_illust}.

We refer to the Vietoris-Rips filtration of the distorted geometric model above as the \emph{distorted filtration} for brevity.
We analyze the distorted filtration in terms of three topological parameters:
the connectivity threshold, the thresholds between which
the first homology group (with coefficients in $\mathbb Z_2$) of the filtration is non-trivial, and
the maximal length of a bar in the persistent barcode in homology dimension $1$.
Indeed, we show that for the former quantities, the model undergoes
a phase transition similar to the standard null models, and we derive
thresholds for these phase transitions;
we postpone the precise statement
of the results to Section~\ref{sec:result_approach}.

For $\sigma<1$, the
thresholds we obtain are asymptotically the same as for
the random geometric complex case; the reason is that the two models can be compared through interleaving. 
This allows us, with some work, to transfer existing results on random geometric complexes to our setting.
What is remarkable, however,
is the shift when $\sigma$ is equal to $1$: in that case, our bound
asymptotically match those of the Erd\H{o}s-R\'enyi model.
This means that our distorted model indeed sits in between the geometric
and non-geometric null model and appears to undergo a phase transition at $\sigma=1$
as well. Moreover, it demonstrates that the asymptotic topological behavior
of the non-geometric null model can be reached even when preserving
significant geometric information in the model (as Figure~\ref{fig:mds_illust} illustrates). The main technical ingredient for the case $\sigma=1$ is
an interesting coupling argument 
that allows the transfer of homological arguments from the Erd\H{o}s-R\'enyi model
to our distorted model.
\subparagraph{Related work.}
Much of the extensive literature concerns the topology of random geometric graphs, Erd\H{o}s-R\'enyi graphs, and their complexes.
We refer readers to existing surveys for background~\cite{kahle2013_topology_RSC_survey, bobrowski2018_top_survey} and to specific studies on maximal persistence~\cite{bobrowski2017_maximally,ababneh2024_maximal}.

The models most closely related to ours are perhaps soft random geometric graphs~\cite{Penrose2016_Soft} and random connection models~\cite{CanTrinh2022_random_conn_model}. 
In these models, edges are sampled independently, with probabilities depending on the distances between points.
Penrose studied connectivity under an exponential decay condition~\cite{Penrose2016_Soft}.

Our model satisfies this condition for $\sigma<1$ due to its bounded range of perturbation.
However, when  $\sigma=1$, the probabilities decay inversely with distance and no longer satisfy this assumption. 
Can and Trinh proved limit theorems for Betti numbers in related connection models, but they focused on the thermodynamic regime~\cite{CanTrinh2022_random_conn_model}.

Other works study network noise through structural modification. 
Kahle, Tian, and Wang bounded the clique number in random geometric graphs after randomly adding or deleting edges~\cite{KahleTianWang2023_On_the_clique_number}.
Blevins, Kim, and Bassett added random weak edges to weighted networks and analyzed the resulting persistent homology~\cite{BlevinsKimBassett2021_Variability}. 
Their approach is primarily computational. 
In contrast, we derive theoretical asymptotic thresholds and maximal persistence bounds under distance distortion.

Further results directly related to our technical contributions
are discussed in Section~\ref{sec:result_approach}.

\section{Main results} \label{sec:result_approach}

We summarize our main results in this section, introducing relevant
definitions as they are required.

\subparagraph{Dissimilarity matrices and distortions.}
A \emph{dissimilarity matrix} is a symmetric square matrix with non-negative
entries and $0$'s along the diagonal. Given such an $(n\times n)$-matrix $A=(a_{ij})$,
a non-negative value $r$ can be associated with a graph on vertex set $\{1,\ldots,n\}$,
containing edge $(i,j)$ with $i\neq j$ if and only if $a_{ij}\leq r$.
This graph is sometimes called a threshold graph for $r$, but we
call it the \emph{Vietoris-Rips graph at scale $r$} to be consistent with
upcoming notions. Note that the construction is functorial,
in the sense that if $r\leq r'$, the Vietoris-Rips graph at scale $r$
is a subgraph of that at scale $r'$.

We fix $\sigma\in[0,1]$ and define the random
process of \emph{distorting} a dissimilarity matrix $A=(a_{ij})$ as follows:
for every $i<j$, we replace $a_{ij}$ with a uniformly random entry in the interval
$[(1-\sigma)a_{ij},(1+\sigma)a_{ij}]$,
and all entries are chosen independently.
The entry $a_{ji}$ is then set to the same value $a_{ij}$ to ensure symmetry
and the diagonal entries remain $0$. In that way, we obtain another
similarity matrix $A'$, which we call a \emph{$\sigma$-distortion} of $A$.

\subparagraph{Poisson point processes.}
Let $d \geq 2$ and  $(\mathbb{T}^d,\rho)$ denote the $d$-dimensional unit torus equipped with its toroidal metric $\rho$.
For $n \in \mathbb{N}$ fixed,
we consider a \emph{homogeneous Poisson point process} $\mathcal{P}_n$ of intensity $n$ on $\mathbb{T}^d$~\cite{Penrose_last2017lectures}.
This means we sample a Poisson random variable $N \sim \text{Poi}(n)$ with mean $n$,
sample a random sequence of points $x_1,x_2,x_3,\dots$
chosen uniformly and independently from $\mathbb{T}^d$, and set $\mathcal{P}_n=\{x_1,\ldots,x_N\}$.
Note that the size of the set $\mathcal{P}_n$
is random but almost surely finite with expectation $n$.
The two major properties of $\mathcal{P}_n$ are that
for any subset $A\subseteq\mathbb{T}^d$, the number of points $|A \cap \mathcal{P}_n|$ has a Poisson distribution with mean $n\operatorname{Vol}(A)$, and the number of points in disjoint such sets $A \cap \mathcal{P}_n$ are independent~\cite{Penrose_last2017lectures}.

\begin{figure}[tbh]
  \centering
  \includegraphics[width=14cm]{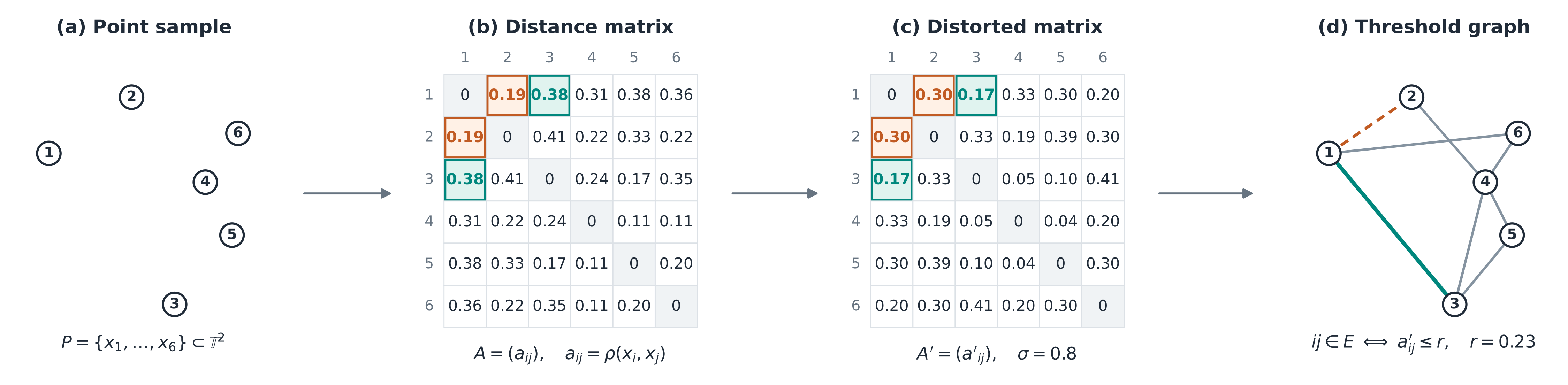}
  \caption{Illustration of the construction of  $\VR^{(1)}_{\sigma}(n,r)$ (on the right)
    out of a point sample (on the left). Note that, for instance, the
    edge $(1,3)$ is in the graph although the points have a large distance,
    because the distortion has decreased their dissimilarity.
    In contrast, the edges $(1,2)$ is not in the graph because their
    dissimiarity was increased above the threshold. Nevertheless, the graph
    mostly contains short edges by design.
  }
  \label{fig:model_illu}
\end{figure}

\subparagraph{Distorted random geometric graphs.}
Fixing the dimension $d$, the intensity $n$, the distortion parameter $\sigma$,
and the threshold $r$, we define a \emph{distorted random geometric graph} $\VR^{(1)}_{\sigma}(n,r)$
as the Vietoris-Rips graph at scale $r$ of a $\sigma$-distortion
of the distance matrix of a Poisson point process $\mathcal{P}_n$ in $\mathbb{T}^d$. See Figure~\ref{fig:model_illu} for an illustration of this process.
(This is the $1$-skeleton of the Vietoris-Rips complex discussed below.) We emphasize that while
the undistorted dissimilarity matrix defines a metric space, the same does
not hold for the distorted one in general because the triangle inequality is not necessarily
preserved by distortion.
Throughout this work, unless explicitly stated otherwise, we assume that $r=r(n)$ is a positive sequence that tends to $0$ as $n$ tends to $\infty$. 

\subparagraph{Connectivity.}
As our first main result, we establish connectivity thresholds for distorted
random geometric graphs, distinguishing the cases $\sigma \in [0,1)$ and $\sigma = 1$. An event $\mathcal{E}$ is said to hold \textit{with high probability} (whp for short) if $\Prob(\mathcal{E})$ tends to $1$  as $n$ tends to $\infty$.

The case $\sigma<1$ uses work of Penrose~\cite[Theorem~13.6]{Penrose2003_rgg} on random geometric graphs, with the phase transition from disconnected to connected taking place at about same
asymptotic function. We restate it in our notation. 
\begin{restatable}{restatablethm}{ThmConnThresless}\label{thm:sigma_less_thres_conn}
Fix $d\geq2$ and $\sigma\in [0,1)$. Let $r_*=(\frac{\log n}{n})^{1/d}$. 

\begin{enumerate}
\item If $r=o\bigl(r_*\bigr)$, then whp $\VR^{(1)}_{\sigma}(n,r)$ is disconnected.
\item If $r=\omega\bigl(r_*\bigr)$, then whp $\VR^{(1)}_{\sigma}(n,r)$ is connected.
\end{enumerate}
\end{restatable}
Note that the above result provides only a \emph{weak threshold},
meaning that the transition is determined up to $o(f)$, $\omega(f)$ for some function $f$, but not up to $(1 \pm \epsilon)f$ for any $\epsilon > 0$ necessary to be a sharp threshold.
However, for the case $\sigma=1$, we do determine a \emph{sharp} threshold, implying a connectivity threshold function around $\frac{\log n}{n}$, which asymptotically corresponds
to the connectivity threshold for the Erd\H{o}s-R\'enyi model~\cite{erdos1960_evolution}.
Recall that $\rho$ is the toroidal metric on $\mathbb{T}^d$.

\begin{restatable}{restatablethm}{ThmConnThres}\label{thm:conn_thres}
Let $c_d=\frac12\int_{\mathbb T^d}\frac{dx}{\rho(0,x)}$ and $a(n)=c_dnr-\log n$. 

\begin{enumerate}
    \item If $a(n)\to-\infty$, then whp
    $\VR^{(1)}_1(n,r)$ is disconnected.

    \item If $a(n)\to+\infty$, then whp
    $\VR^{(1)}_1(n,r)$ is connected.

    \item If $a(n)\to c\in\mathbb{R}$, then 
    $\Prob\bigl(\VR^{(1)}_1(n,r) \text{ is connected}\bigr) \to e^{-e^{-c}}$.
\end{enumerate}
\end{restatable}
The proof follows standard arguments for connectivity in Erd\H{o}s-R\'enyi random graphs~\cite{Penrose2003_rgg,frieze_2016_introduction}, although some technical estimates require additional care in our setting. 
We defer the details to Appendix~\ref{app:connectivity}.

\subparagraph{Vietoris-Rips complexes and homology.}
The \emph{clique complex} of a graph $G$ is an (abstract) simplicial complex on the vertex set of $G$
whose simplices are the cliques of $G$. We define the (random) \emph{Vietoris-Rips complex} $\VR_\sigma(n,r)$ as the clique
complex of the corresponding Vietoris-Rips graph $\VR^{(1)}_\sigma(n,r)$. Vice versa, the Vietoris-Rips graph is the $1$-skeleton of $\VR_{\sigma}(n,r)$, justifying the notation
$\VR^{(1)}_\sigma(n,r)$.

We assume familiarity with (simplicial) homology groups~\cite{munkres}.
In what follows, we focus on homology $H_1$ in dimension $1$. As it is well-known,
that homology group only depends on $0$-simplices, $1$-simplices, and $2$-simplices (i.e., on the $2$-skeleton), and we will generally ignore higher dimensional simplices in our arguments.

Moreover, homology depends on the choice of a coefficient ring or field, and in this work,
we will restrict to homology with coefficients in $\mathbb{Z}_2$, which is a standard choice
in topological data analysis. We will omit that base field in our writing
and use $H_1(\VR_\sigma(n,r))$ to denote the first $\mathbb{Z}_2$-homology group
of the Vietoris-Rips complex $\VR_\sigma(n,r)$ of our distorted random geometric process.

\subparagraph{Appearance and disappearance of the first homology.}
It is evident that the first homology group $H_1$ is trivial for very small values
of $r$ (because of the lack of edges) as well as for very large values of $r$
(because of the abundance of triangles, making all cycles boundaries).
In between, there is a range of values for $r$ where the homology group
is non-trivial. 

Our second main specifies this range of $r$ for which $H_1$ is non-trivial, again distinguishing the cases $\sigma \in [0,1)$ and $\sigma = 1$. The following result deals with the case $\sigma \in [0,1)$.

\begin{restatable}{restatablethm}{ThmVanishLess}\label{thm:sigma_less_h1_thres}
Let $d\geq2$ and  fix $\sigma\in [0,1)$. 
There exist constants $0 < C_1 <C_2<\infty$ such that the following hold.
\begin{enumerate}
    \item If $r=o(n^{-\frac{4}{3d}})$ or $r\geq C_2$, then whp $H_1(\VR_\sigma(n,r))=0$.
    \item If $r=\omega(n^{-\frac{4}{3d}})$ and $r\leq C_1$, then whp $H_1(\VR_\sigma(n,r))\neq 0$.
\end{enumerate}
\end{restatable}

The lower bound $n^{-\frac{4}{3d}}$ matches previous
work for the geometric case~\cite{Kahle2017_RandomSimplicial}, while
the constants in the upper bound were not explicitly addressed in the previous literature for the geometric case, but can be derived from
the work of Bobrowski and Skraba~\cite{bobrowski2022_homological}
on toroidal point clouds. Our proof analysis via interleaving will be given in Section~\ref{sec:thres_hom}.

For the non-geometric case of clique complexes on Erd\'os-R\'enyi random graphs, the established weak thresholds
between which $H_1$ is non-trivial are $\frac{1}{n}$ and $\sqrt{\frac{\log n}{n}}$ \cite{Kahle2009_Clique,demarco2013_triangle_sp}. (For higher homology groups, similar sharp threshold results were obtained in~\cite{Kahle2012_SharpVT} but only with $\mathbb{Q}$-coefficients as opposed to $\mathbb{Z}_2$-coefficients.)
We show that the same bounds apply to our Vietoris-Rips complex $\VR_{\sigma}(n,r)$ in the $\sigma=1$ case.

\begin{restatable}{restatablethm}{ThmVanish}\label{thm:h1_thres}
The following hold. 
\begin{enumerate}
  \item If 
    $r=o(n^{-1})$ or $r=\omega\!\left(\sqrt{\frac{\log n}{n}}\right)$, 
    then whp
    $H_1(\VR_1(n,r))=0$.
    \item If
    $r=\omega(n^{-1})$ and  $r=o\!\left(\sqrt{\frac{\log n}{n}}\right)$, 
    then whp
    $H_1(\VR_1(n,r))\neq 0$.
 
\end{enumerate}
\end{restatable}

The result uses two arguments.
First, similar to previous work on clique complexes, for $r=o(n^{-1})$, it is very unlikely that the
Vietoris-Rips graph contains a cycle of length at least $4$, which is necessary
for a non-trivial cycle in $H_1$. Furthermore, in the range
from $\omega(n^{-1})$ to $o(\frac{1}{\sqrt{n}})$,
the number of edges dominates the number of vertices and triangles,
so the presence of non-trivial cycles is likely. This settles the lower
bound for the presence of non-trivial $H_1$. Second, for the upper bound,
our main insight is that $\VR_1(n,r)$ can be coupled to contain an Erd\H{o}s-R\'enyi graph
(with appropriate edge probability) almost surely, and the excess edges
of the Vietoris-Rips graph will not contribute additional homology.
Hence, this coupling allows us to transfer known results on the homology
of Erd\H{o}s-R\'enyi graphs and their clique complexes to our setting.
We will give more details in Section~\ref{sec:thres_hom}.

\subparagraph{Persistent homology.}
For $r\leq r'$, under an easy coupling the complex $\VR_\sigma(n,r)$ is a subcomplex
of $\VR_\sigma(n,r')$. Consequently,
the Vietoris-Rips complexes at different scales form a nested sequence
of simplicial complexes, called a filtration.
Functoriality of homology (for a fixed dimension)
yields a linear sequence of their homology groups, called the
\emph{persistence module} of the Vietoris-Rips filtration.
It can be described combinatorially as a collection of bars,
called the \emph{persistence barcode}, where each bar has a birth time $r$
and a death time $s$ and represents a topological feature that is present
in the filtration. The larger the difference of birth and death, the more
important a feature is usually considered in the data set.

\subparagraph{Most persistent cycles.}
We study the length of the most persistent bar
of the barcode. To this end, we generate a distorted dissimilarity matrix
for a Poisson process with parameters $n,\sigma$ as before.
Varying the threshold $r$ gives rise to a Vietoris-Rips filtration,
and we let $B_{\sigma}(n)$ denote its barcode in homology dimension $1$.
Note that $B_{\sigma}(n)$ consists of finitely many pairs
$(r,s)$, and we set the random variable
\[M_\sigma(n):=\sup\left\{\frac{s}{r}\mid (r,s)\in B_{\sigma}(n), 0 < r < s\right\}\]
(with $M_\sigma(n)=0$ if $B_{\sigma}(d, n)$ is empty).
Our third main result is the analysis of $M_\sigma(n)$.
\begin{restatable}{restatablethm}{ThmPersMaxSigmaless}\label{thm:sigma_less_max_pers}
Fix $d\geq 2$ and $\sigma \in [0,1)$. Then whp $M_\sigma(n)=\Theta(n^{\frac{1}{d}})$. 
\end{restatable}
The only existing result on the maximal persistent $1$-cycle in a geometric
setting states that it has a length of order $\frac{\log n}{\log \log n}$, but
for a point set sampled from the unit cube~\cite{bobrowski2017_maximally}. Our case has a much longer
persistent bar because the torus has non-trivial $H_1$ homology,
and representative cycles of the homology tend to exist over a larger range
of scales. 
The bound of $n^{\frac{1}{d}}$ does not appear in the literature (even for $\sigma=0$)
but can be derived from work of Bobrowski and Skraba~\cite{bobrowski2022_homological} adapted to our setup. We will give further details in Section~\ref{sec:max_pers}.

For Erd\H{o}s-R\'enyi filtrations, Ababneh and Kahle~\cite{ababneh2024_maximal}
obtained an exponent of $n^{\frac{1}{2}+o(1)}$ for the most persistent cycle,
and our bound for $\sigma=1$ agrees with that case.

\begin{restatable}{restatablethm}{ThmPersMax}\label{thm:max_pers}
    Let $d\geq 2$. Then whp $M_1(n)=n^{\frac{1}{2}+o(1)}$.
\end{restatable}

Like before, we obtain this result via our new coupling with an Erd\H{o}s-R\'enyi complex.
However, our analysis of the Erd\H{o}s-R\'enyi complex differs from the
aforementioned paper by Ababneh and Kahle~\cite{ababneh2024_maximal}. Namely,
we avoid counting minimal obstructions and rather argue directly
via the abundance of maximal edges.
Therefore, our proof
may be viewed as an alternative proof for the maximal persistent cycle
for the Erd\H{o}s-R\'enyi clique complex, in the case of homology dimension $1$.

\subparagraph{Outline of the paper.}

In Section~\ref{sec:thres_hom},  we collect  structural properties regarding our complexes and develop the machinery needed to our main results on the  homology threshold.
We proceed to explore the most persistent cycle in Section~\ref{sec:max_pers}.

%-------------------------------------------------

\section{First homology threshold}\label{sec:thres_hom}

As discussed in the preceding section, the arguments for determining the first homology thresholds differ for $\sigma \in [0,1)$ and $\sigma=1$. 
We treat these two cases separately.

We will often write $\VR_\sigma(n,r') \subseteq \VR_\sigma(n,r)$ for $r' \le r$. This is shorthand for saying that there is a \textit{canonical coupling} of these two random complexes in which this inclusion holds almost surely. Namely, we generate a point set via the Poisson point process with intensity $n$ once, and we construct the two complexes based on this same point set. (The inclusion clearly does not hold if the complexes are constructed independently.)

\subsection{Proof of Theorem~\ref{thm:sigma_less_h1_thres}}

Let $\sigma \in [0,1)$. 
By definition of $\VR_\sigma(n,r)$, a distance $\rho$ between two points is distorted to a value in the interval $[(1-\sigma)\rho, (1+\sigma)\rho]$. 
Thus, we obtain the following interleaving with the random geometric complex $\VR_0(n,r)$ (under the canonical coupling):
\begin{equation}\label{al:interleaving}
\VR_0\left(n,\frac{r}{1+\sigma}\right)
\subseteq \VR_\sigma(n,r)
\subseteq \VR_0\left(n,\frac{r}{1-\sigma}\right).
\end{equation}

This does not immediately imply our connectivity threshold results, but it allows us to adapt a four-cycle argument of Kahle~\cite{Kahle2011_RandomGeomComp} and percolation argument of Bobrowski and Skraba \cite{bobrowski2022_homological} for the proof. 

The number of connected induced subgraphs of size $4$ is $O(n^4r^{3d})$ because such a graph requires three edges.
%$O(n^4\bigr(\frac{r}{1-\sigma}\bigr)^{3d})=O(n^4r^{3d})$.
This identifies a critical threshold of order $n^{-\frac{4}{3d}}$.
Below this scale, with high probabilty, no such components exits to support a non-trivial first homology.
Above this scale, when $nr^d=O(1)$, we construct a four-cycle near the corners of a spatial square of four points. 
By considering the metric distortion, we ensure the four-cycle edges are present while the diagonals remain absent. This guarantees non-trivial homology.
The full proof is deferred to Appendix~\ref{app:complement_hom_thres}.

\begin{restatable}{restatablelemma}{LemSigmaLessOneHom}\label{lem:sigma_sparse_h1}

\begin{enumerate} Let $d \geq 2$ and $\sigma \in [0, 1)$.
    \item If $r=o(n^{-\frac{4}{3d}})$, then whp $H_1(\VR_{\sigma}(n,r))=0$.
    \item If $r=\omega(n^{-\frac{4}{3d}})$ and $nr^d=O(1)$, then whp $H_1(\VR_{\sigma}(n,r))\neq0$.
\end{enumerate}
\end{restatable}

The four-cycle argument of Kahle~\cite{Kahle2011_RandomGeomComp} only works up to order $O(n^{-\frac{1}{d}})$.
Beyond this range, 
we need to use the homology of the ambient torus. 
To this end, we apply results of Bobrowski and Skraba~\cite{bobrowski2022_homological}.
The major idea is to identify at which scale the union of balls captures nontrivial homology classes of the ambient torus.

Let $\U(n,r)$ denote the (random) union of balls of radius $r$ centered at the points of $\mathcal{P}_n$. 
Let $\lambda_c$ be the so-called \textit{percolation threshold} in $\mathbb R^d$, i.e.,
the infimum intensity $n$ such that the connected component of the union of unit balls $\U(n,1)$ contains the origin with positive probability.
A result of Bobrowski and Skraba~\cite[Theorem~3.1]{bobrowski2022_homological} states that, for $\lambda>\lambda_c$ and $r'=\left(\frac{\lambda}{n}\right)^{1/d}$, the induced homomorphism 
$H_1(\U(n,r'))\longrightarrow H_1(\mathbb{T}^d)$ 
is surjective with high probability. 
We use this statement in the following form.

\begin{restatable}{restatablelemma}{TorusHom}\label{lem:torus_homology}
Let $d\geq2$ and $\sigma \in[0,1)$.
Let $\lambda_c$ be the percolation threshold in $\mathbb R^d$.
Fix $\lambda>\lambda_c$ and set $r=2(1+\sigma)(\frac{\lambda}{n})^{\frac{1}{d}}$.
There exists a constant $s_0>0$ such that for all sufficiently large $n$, the image of the induced homomorphism 
\[
  H_1(\VR_{\sigma}(n,r)) \to H_1\left(\VR_{\sigma}\left(n,\frac{1-\sigma}{2}s_0\right)\right)
\]
 has dimension at least $d$.
In particular, whp $H_1(\VR_{\sigma}(n,s)) \neq 0$ simultaneously for all $s \in[r,\frac{1-\sigma}{2}s_0]$.
\end{restatable}

\begin{proof}
Let $\lambda>\lambda_c$ and $r'=\left(\frac{\lambda}{n}\right)^{1/d}=\frac{r}{2(1+\sigma)}$.
There exists a constant $s_0 \in (0,\frac{1}{4})$ such that open balls of radius $s_0$ (with respect to the toroidal metric) are contractible sets in the torus $\mathbb{T}^d$.
Then, any finite intersection of open balls of radius $s_0$ is empty or contractible.
Since $s_0$ is constant, the union of balls $\U(n,s_0)$ covers the torus $\mathbb{T}^d$ whp (as $n \to \infty$), i.e., $\U(n,s_0) = \mathbb{T}^d$ whp.
Therefore, by Bobrowski and Skraba ~\cite[Theorem~3.1]{bobrowski2022_homological}, the homomorphism 
$H_1(\U(n,r')) \to H_1(\U(n,s_0))$ 
is surjective whp. 
This homomorphism has rank $d$  because $\dim H_1(\mathbb T^d)=d$.
By the functorial Nerve Theorem~\cite[Theorem~5.9]{BauerKerberRollRolle2023_unified}, the homomorphism 
$ H_1(\Cech(n,r')) \longrightarrow H_1(\Cech(n,s_0))$
has rank $d$.
Here, $\Cech(n,r)$ denotes the \textit{(random) \v{C}ech complex} of $\mathcal{P}_n$, where a subset $\{x_0,\dots, x_k\}$ of $\mathcal{P}_n$ forms a simplex in $\Cech(n,r)$  if and only if the $r$-balls centered at $x_0,\dots, x_k$ have a nonempty intersection.

Now, for a sufficiently large $n$, $r = r(n)$ tends to $0$ and so $r<\frac{1-\sigma}{2}s_0=:s_{\sigma}$. 
Then the standard \textit{\v{C}ech-Rips interleaving}~\cite{deSilva2007_coverage} and \eqref{al:interleaving}, both under the canonical coupling, yield
\[
\Cech(n,r')
\subseteq \VR_0(n,2r')
\subseteq \VR_{\sigma}(n,r)
\subseteq \VR_{\sigma}(n,s_{\sigma})
\subseteq \VR_0\left(n,\frac{s_0}{2}\right)
\subseteq \Cech(n,s_0).
\]
Therefore, the induced homomorphism 
$H_1( \Cech(n,r')) \to  H_1( \Cech(n,s_0))$ 
factors as 
\[
H_1(\Cech(n,r')) \to 
H_1(\VR_{\sigma}(n,r)) \to 
H_1(\VR_{\sigma}(n,s_{\sigma})) \to
H_1(\Cech(n,s_0)).
\]
%Because the first to last homomorphism has rank $d$.
Hence, whp the rank of the homomorphism of the middle map is at least $d$, meaning that the image has dimension at least $d$. 
\end{proof}

We will use this lemma again in Section~\ref{sec:max_pers}.
Here, we can complete the proof of Theorem~\ref{thm:sigma_less_h1_thres}.

\begin{proof}[Proof of Theorem~\ref{thm:sigma_less_h1_thres}]
If $r=o(n^{-\frac{4}{3d}})$, then Lemma~\ref{lem:sigma_sparse_h1} gives that $H_1(\VR_{\sigma}(n,r))=0$ whp.
If $r=\omega(n^{-\frac{4}{3d}})$ and $nr^d=O(1)$,
then by Lemma~\ref{lem:sigma_sparse_h1}, $H_1(\VR_{\sigma}(n,r))\neq 0$. 
If $r=\Omega(n^{-\frac{1}{d}})$, then we choose $C_1=\frac{1-\sigma}{16}$ and apply Lemma~\ref{lem:torus_homology} (with $s_0=\frac{1}{8}$) to complete the proof of the non-vanishing part.
Finally, since the diameter of $\mathbb T^d$ is $\sqrt d/2$,
the first inclusion of the interleaving~\eqref{al:interleaving}
% $ \VR_0\left(n,\frac{r}{1+\sigma}\right)\subseteq \VR_\sigma(n,r) $
implies that there is a constant $C_2>0$ such that $\VR_\sigma(n,r)$ is a simplex for $r\geq C_2$.
Hence, with high probability $H_1(\VR_\sigma(n,r))=0$ for $r \geq C_2$.
\end{proof}

\subsection{Proof of Theorem~\ref{thm:h1_thres}}

\subparagraph{Appearance of the first homology.}

Let $f_0, f_1$, and $f_2$ be the number of vertices, edges, and triangles in the distorted Vietoris-Rips complex $\VR_1(n,r)$, respectively.
Estimates in Appendix~\ref{app:edge_tri_cycle} imply that there exist constants $a,b>0$, depending only on $d$, such that $f_0 \leq 2n$, $f_1\geq an^2r$, and $f_2\leq bn^3r^3$ with high probability.
We use these to establish the following.

\begin{restatable}{restatablelemma}{NonVanishUp}\label{lem:non_vanish_up}
    If $r=\omega(n^{-1})$ and $r=o(\frac{1}{\sqrt{n}})$, then whp $ H_1(\VR_1(n,r))\neq 0$.
\end{restatable}
\begin{proof}
    Suppose that $r=\omega(n^{-1})$ and $r=o(\frac{1}{\sqrt{n}})$.
    First we show that the number of number of edges dominates the number of vertices and triangles. 
    Indeed, by the estimate above, whp
    $
    \frac{f_0+f_2}{f_1}
    \leq \frac{2}{anr}+\frac{b}{a}nr^2
    =o(1)
    $.
    Thus, whp $f_1>f_0+f_2$. Now let $\beta_1(n):=\dim H_1(\VR_1(n,r))$ be the first Betti number of $\VR_1(n,r)$. 
    It follows by the Morse inequality~\cite{Hatcher_2001_algebraic} that whp
    $\beta_1(n) \geq f_1 - f_0 - f_2>0$. 
    Hence, whp $H_1(\VR_1(n,r)) \neq 0$.
\end{proof}

Recall that if the complex $\VR_1(n,r)$ has non-trivial $H_1$ homology, then it must have an induced cycle of length at least $4$. 
We estimate the expected number of these cycles in the next lemma (Appendix~\ref{app:edge_tri_cycle}).

\begin{restatable}{restatablelemma}{LemCycle}\label{lem:induced_cycle_count}
    If $Z_{\ell,r}$ is the number of induced cycles of length $\ell \geq 4$ in $\VR^{(1)}_1(n,r)$, then
      $
      \Exp(Z_{\ell,r}) \leq \frac{(C_d nr)^\ell}{\ell}
      $
      for some constant $C_d > 0$ depending only on $d$.
\end{restatable}

\begin{restatable}{restatablelemma}{VanishLow}\label{lem:first_appear}
    Let $d \geq 2$.
    If $r = o(n^{-1})$, then whp $H_1(\VR_1(n,r)) = 0$. 
\end{restatable}

\begin{proof}
    Suppose that $r=o(n^{-1})$.
    Let $Z:=\sum_{\ell \geq 4} Z_{\ell,r}$ be the total number of induced cycles of length at least $4$ in $\VR_1(n,r)$.
    Note that $\{H_1(\VR_1(n,r))\neq 0\} \subseteq \{Z \geq 1 \}$.
    By Markov's inequality~\cite[Lemma~20.1]{frieze_2016_introduction} and Lemma~\ref{lem:induced_cycle_count}, we obtain that
    \[
      \Prob(H_1(\VR_1(n,r))\neq 0)
      \leq \sum_{\ell \geq 4} \Exp(Z_{\ell,r})
      \leq \frac{(C_d nr)^4}{4(1 - C_d nr)}
      = o(1),
    \]
with the last inequality holding by comparing to a geometric series.
\end{proof}

\subparagraph{Disappearance of the first homology.} 
Let $\G(m,p)$ denote the Erd\H{o}s-R\'enyi random graph on $m$ vertices, where each edge is present independently with probability $p$.
We develop a new coupling that identifies an Erd\H{o}s-R\'enyi subgraph of the $1$-distorted graph $\VR^{(1)}_1(n,r)$.
\begin{restatable}{restatablelemma}{Coupling}\label{lem:coupling_pert_erdos}
Let $m=|\mathcal P_n|$ and $p=\min\{1,r/\sqrt d\}$.
Then the random graphs $\VR^{(1)}_1(n,r)$ and $\G(m,p)$ can be coupled on the same vertex set such that $\G(m,p) \subseteq \VR^{(1)}_1(n,r)$ almost surely.
\end{restatable}
The proof is in Appendix~\ref{app:coupling_common_neigb}. We denote by $\X(m,p)$ the clique complex of $\G(m,p)$. 
We will use Lemma~\ref{lem:coupling_pert_erdos} at the level of complexes, so $\X(m,p) \subseteq \VR_1(n,r)$ almost surely.

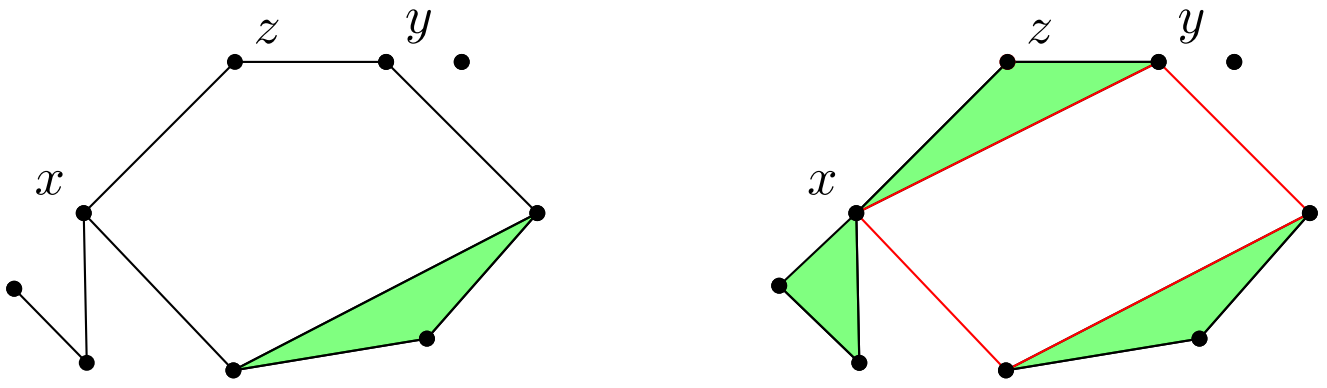
\begin{figure}[tbph]
    \centering
        \begin{tikzpicture}[scale=1]
              % Coordinates
              \coordinate (A) at (13.54, 3.50);
              \coordinate (B) at (14.00, 4.00);
              \coordinate (C) at (14.02, 3.01);
              \coordinate (D) at (16.00, 5.00);
              \coordinate (E) at (15.00, 5.00);
              \coordinate (F) at (17.00, 4.00);
              \coordinate (I) at (14.99, 2.96);
              \coordinate (J) at (16.27, 3.17);
              \coordinate (K) at (16.50, 5.00);
            
              % Drawing
              \draw (A) -- (C);
              \draw (C) -- (B);
              \draw (B) -- (I);
              \draw (I) -- (F);
              \draw (F) -- (D);
              \draw (D) -- (E);
              \draw (B) -- (E);
              \draw (J) -- (F);
              \draw (I) -- (J);
              \filldraw[fill=green, fill opacity=0.5] (I) -- (F) -- (J) -- cycle;
              \fill[black] (A) circle (1.5pt);
              \node[above left, black] at (A) {};
              \fill[black] (B) circle (1.5pt);
              \node[above left, black] at (B) {};
              \fill[black] (C) circle (1.5pt);
              \node[below right] at (C) {};
              \fill[black] (D) circle (1.5pt);
              \node[above right, black] at (D) {};
              \fill[black] (E) circle (1.5pt);
              \node[above right] at (E) {};
              \fill[black] (F) circle (1.5pt);
              \node[above right, black] at (F) {};
              \fill[black] (I) circle (1.5pt);
              \node[below left, black] at (I) {};
              \fill[black] (J) circle (1.5pt);
              \node[below right, black] at (J) {};
              \fill[black] (K) circle (1.5pt);
              \node[above right, black] at (K) {};
              \fill[black] (A) circle (1.5pt);
              \node[above left, black] at (A) {};
              \fill[black] (B) circle (1.5pt);
              \node[above left, black] at (B) {$x$};
              %\fill[black] (C) circle (1.5pt);
              \node[below right] at (C) {};
              \fill[black] (D) circle (1.5pt);
              \node[above right, black] at (D) {$y$};
              %\fill[red] (E) circle (1.5pt);
              \node[above right] at (E) {$z$};
              \fill[black] (F) circle (1.5pt);
              \node[above right, black] at (F) {};
              \fill[black] (I) circle (1.5pt);
              \node[below left, black] at (I) {};
              \fill[black] (J) circle (1.5pt);
              \node[below right, black] at (J) {};
              \fill[black] (K) circle (1.5pt);
              \node[above right, black] at (K) {};
            \end{tikzpicture}
            \hspace{1cm}%
            \begin{tikzpicture}[scale=1]
              % Coordinates
              \coordinate (A) at (13.49, 3.52);
              \coordinate (B) at (14.00, 4.00);
              \coordinate (C) at (14.02, 3.01);
              \coordinate (D) at (16.00, 5.00);
              \coordinate (E) at (15.00, 5.00);
              \coordinate (F) at (17.00, 4.00);
              \coordinate (I) at (14.99, 2.96);
              \coordinate (J) at (16.27, 3.17);
              \coordinate (K) at (16.50, 5.00);
            
              % Drawing
              \draw (A) -- (C);
              \draw (C) -- (B);
              \draw [red](B) -- (I);
              
              \draw[red] (F) -- (D);
              \draw(D) -- (E);
              \draw (B) -- (E);
              \draw (J) -- (F);
              \draw (I) -- (J);
              \filldraw[fill=green, fill opacity=0.5] (I) -- (F) -- (J) -- cycle;
              %\draw (A) -- (B);
              %\draw (B) -- (D);
              \filldraw[fill=green, fill opacity=0.5] (B) -- (E) -- (D) -- cycle;
              \filldraw[fill=green, fill opacity=0.5] (A) -- (B) -- (C) -- cycle;
              \draw[red] (I) -- (F);
              \draw [red](B) -- (D);
              \fill[black] (A) circle (1.5pt);
              \node[above left, black] at (A) {};
              \fill[black] (B) circle (1.5pt);
              \node[above left, black] at (B) {$x$};
              \fill[black] (C) circle (1.5pt);
              \node[below right] at (C) {};
              \fill[black] (D) circle (1.5pt);
              \node[above right, black] at (D) {$y$};
              \fill[red] (E) circle (1.5pt);
              \node[above right] at (E) {$z$};
              \fill[black] (F) circle (1.5pt);
              \node[above right, black] at (F) {};
              \fill[black] (I) circle (1.5pt);
              \node[below left, black] at (I) {};
              \fill[black] (J) circle (1.5pt);
              \node[below right, black] at (J) {};
              \fill[black] (K) circle (1.5pt);
              \node[above right, black] at (K) {};
              \fill[black] (A) circle (1.5pt);
              \node[above left, black] at (A) {};
              \fill[black] (B) circle (1.5pt);
              \node[above left, black] at (B) {};
              \fill[black] (C) circle (1.5pt);
              \node[below right] at (C) {};
              \fill[black] (D) circle (1.5pt);
              %\node[above right, black] at (D) {$x_6$};
              \fill[black] (E) circle (1.5pt);
              %\node[above right, red] at (E) {$z_1$};
              \fill[black] (F) circle (1.5pt);
              \node[above right, black] at (F) {};
              \fill[black] (I) circle (1.5pt);
              \node[below left, black] at (I) {};
              \fill[black] (J) circle (1.5pt);
              \node[below right, black] at (J) {};
              \fill[black] (K) circle (1.5pt);
              \node[above right, black] at (K) {};
            \end{tikzpicture}
    \caption{The  edge $(x,y)$ can be replaced, up to homology, by a two-edge path $[x,z]+[z,y]$ through a common neighbor $z$. The cycle (red on the right) is homologous to a cycle on the left.}
    \label{fig:simplicial_surject}
\end{figure}

A vertex $z$ is a \emph{common neighbor} of $x$ and $y$ in $Y$ if both $(x,z)$ and $(y,z)$ are edges of $Y$.
We show in the next lemma how this condition allows us to transfer vanishing of the first homology from a subcomplex to a larger clique complex.
See Figure~\ref{fig:simplicial_surject}.

\begin{lemma}\label{lem:alg_subgroup_hom_reduct}
    Let $Y\subseteq K$ be clique complexes on the same vertex set.
    Suppose that for every edge $(x,y)$ in $K$ not in $Y$, $x$ and $y$
    have a common neighbor in $Y$.
    Then the inclusion $ Y \hookrightarrow K$ induces a surjective homomorphism
    $H_1(Y) \rightarrow H_1(K)$.
\end{lemma}

\begin{proof}
    Let $\gamma$ be a $1$-cycle in $K$. 
    Let $(x,y)$ be an edge of $\gamma$ not in $Y$ with common neighbor $z$ in $Y$. 
    Because $K$ is a clique complex, $[x,y,z]$ is a $2$-simplex of $K$ and
    $\partial_2[x,y,z] = [x,y]+[x,z]+[y,z]$.
    Thus, modulo boundaries in $K$, we can replace $[x,y]$ by the two-edge path $[x,z]+[z,y]$ in $Y$.
    Repeating this process gives a $1$-chain $\gamma'$  in $Y$ that is homologous to $\gamma$ in $K$.
    Since $\partial_1\gamma=0$ and $\gamma'-\gamma$ is a boundary, we also have $\partial_1\gamma'=0$.
    Hence, $\gamma'$ is a cycle in $Y$ representing the same homology class as $\gamma$ in $K$. This proves surjectivity.
\end{proof}

To apply the preceding algebraic lemma, we use the following lemma stating that the common-neighbor condition holds with high probability for the coupled complex.

\begin{restatable}{restatablelemma}{LemComNeighb}\label{lem:common_neighb}
     Let $\epsilon >\sqrt{\frac{3d}{2}}$ and $r>\epsilon\sqrt{\frac{\log n}{n}}$.
     Then whp  every edge of $\VR_1(n,r)$ not in $\X(m,p)$ has a common neighbor in $\X(m,p)$.
\end{restatable}
The proof, found in Appendix~\ref{app:complement_hom_thres}, is achieved by the coupling in Lemma~\ref{lem:coupling_pert_erdos} and counting the number of edges whose endpoints have no common neighbors in the graph $\G(m,p)$.
We now have the ingredients to establish the disappearance threshold for the first homology.

\begin{theorem}\label{thm:nonvanish_to_vanish_upperside}
    If $\epsilon >\sqrt{\frac{3d}{2}}$ and 
    $r>\epsilon\sqrt{\frac{\log n}{n}}$, then whp $H_1(\VR_1(n,r)) = 0$.
\end{theorem}

\begin{proof}
    We apply a result of DeMarco, Hamm, and Kahn~\cite[Theorem~1.2]{demarco2013_triangle_sp}, which states that if $p>\sqrt{\frac 3 2}\sqrt{\frac{\log m}{m}}$ then  with high probability $H_1(\X(m,p)) = 0$. (This is the $1$-dimensional $\mathbb{Z}_2$-homology version of a theorem of Kahle~\cite{Kahle2009_Clique,Kahle2012_SharpVT}.)

    Recall that for $m=|\mathcal P_n|$ and $p=\min\{1,r/\sqrt d\}$, $\X(m,p)$ is a subcomplex of $\VR_1(n,r)$ almost surely under the coupling from Lemma~\ref{lem:coupling_pert_erdos}.
    Let $\epsilon> \sqrt{3d/2}$ and $r>\epsilon \sqrt{\log n /n }$.
    If $r\geq\sqrt d$, then $\VR_1(n,r)$ is a simplex.
    Otherwise, we have $p = r/\sqrt{d}$. 
    Choose  a constant $c$ with $\sqrt{\frac{3}{2}} < c < \frac{\epsilon}{\sqrt{d}}$ 
    and set $\delta = 1 - \frac{c^2 d}{\epsilon^2} \in (0,1)$, 
    so that $\frac{\epsilon}{\sqrt{d}}\sqrt{1-\delta} = c$.
    Since $m \sim \operatorname{Poi}(n)$, Chebyshev's inequality~\cite[Lemma~20.3]{frieze_2016_introduction} yields 
    $\Prob\bigl(m < (1-\delta)n\bigr) \le \frac{1}{\delta^2 n} = o(1)$.
    Then $m \ge (1-\delta)n$ with high probability.
    Because $x \mapsto \frac{\log x}{x}$ is decreasing on $[e,\infty)$, whenever $m \ge (1-\delta)n \ge e$ we have
    $
      \frac{\log m}{m} \le \frac{\log((1-\delta)n)}{(1-\delta)n} < \frac{1}{1-\delta}\frac{\log n}{n}
    $.
    Therefore
    \[
      p > \frac{\epsilon}{\sqrt{d}}\sqrt{\frac{\log n}{n}} > \frac{\epsilon}{\sqrt{d}}\sqrt{1-\delta}\sqrt{\frac{\log m}{m}} = c\sqrt{\frac{\log m}{m}}.
    \]
    Conditional on $m \ge (1-\delta)n$,
    because $c>\sqrt{\frac32}$, by the above theorem of DeMarco, Hamm, and Kahn~\cite{demarco2013_triangle_sp} we have $H_1(\X(m,p)) = 0$.
    Moreover, by Lemma~\ref{lem:common_neighb} every edge of $\VR_1(n,r)$ not in $\X(m,p)$ has a common neighbor in $\X(m,p)$.
    This implies by Lemma~\ref{lem:alg_subgroup_hom_reduct} that $H_1(\X(m,p)) \to H_1(\VR_1(n,r))$ is surjective.    
    Hence, whp $H_1(\VR_1(n,r))=0$.
\end{proof}

\subparagraph{Non-vanishing homology.}

We call an edge \emph{maximal} if it is not contained in any triangle.
For a clique complex, maximality is equivalent to the property that the endpoints of any edge have no common neighbors.
In what follows, we argue that there is a maximal edge that lies on a $1$-cycle of $\VR_1(n,r)$, which implies that such a cycle cannot be a boundary, and thus that cycle represents a nonzero homology class in $H_1(\VR_1(n,r))$.

\begin{lemma}\label{lem:det_non_vanish_upper}
If a $1$-cycle in a simplicial complex $K$ has a maximal edge, then $H_1(K)\neq0$.
\end{lemma}

To apply this lemma to our distorted complex $\VR_1(n,r)$, we first show that this complex has maximal edges with high probability. Again, we utilize the coupling from Lemma~\ref{lem:coupling_pert_erdos} where the Erd\H{o}s-R\'enyi random graph $\G(m,p)$ is a subgraph of $\VR_1^{(1)}(n,r)$ almost surely, and $\X(m,p)$ is the clique complex of $\G(m,p)$.

\begin{restatable}{restatablelemma}{ExistMaxEdgeWeek}\label{lem:maximal_edge_exist_week}
There exists a constant $\epsilon_d>0$, depending only on $d$, such that if 
\[
\frac{1}{n^{1/2}(\log n)^{1/4}} < r \leq \epsilon_d\sqrt{\frac{\log n}{n}},
\]
then whp $\X(m,p)$ contains an edge that is maximal in $\VR_1(n,r)$.
\end{restatable}

To prove this lemma (see Appendix~\ref{app:max_edge_strong}), we count the number of edges of $\G(m,p)$ which have no common neighbor in $\VR^{(1)}_1(n,r)$. 
For a sufficiently small choice of $\epsilon_d$, the expected number of such edges tends to infinity. 
We use the second moment method to show that one such edge exists with high probability.

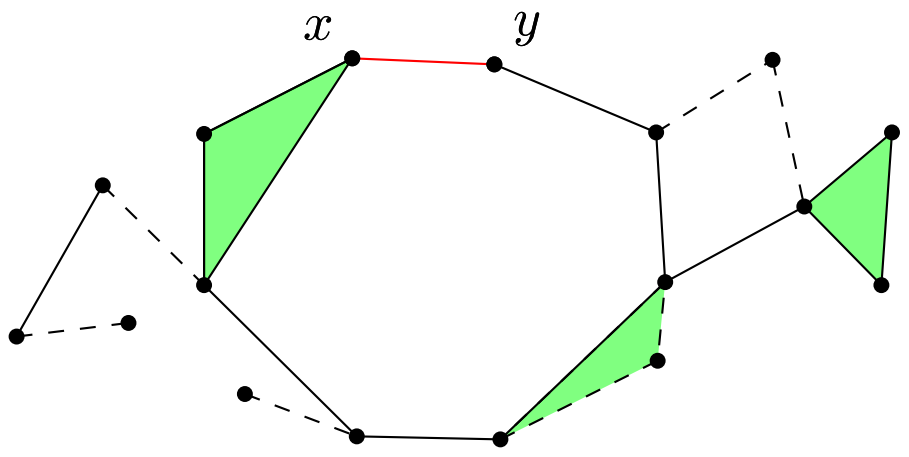
\begin{figure}[thbp]
    \centering
    \begin{tikzpicture}[scale=1]
  % Coordinates
  \coordinate (A) at (3.00, 5.00);
  \coordinate (B) at (3.00, 4.00);
  \coordinate (C) at (4.01, 3.00);
  \coordinate (D) at (4.96, 2.98);
  \coordinate (E) at (6.05, 4.02);
  \coordinate (F) at (5.99, 5.01);
  \coordinate (G) at (4.92, 5.46);
  \coordinate (H) at (3.98, 5.50);
  \coordinate (I) at (2.33, 4.66);
  \coordinate (J) at (1.76, 3.66);
  \coordinate (K) at (3.27, 3.28);
  \coordinate (L) at (6.97, 4.52);
  \coordinate (O) at (6.76, 5.49);
  \coordinate (P) at (2.50, 3.75);
  \coordinate (Q) at (6.00, 3.50);
  \coordinate (M) at (7.48, 4.00);
  \coordinate (N) at (7.55, 5.01);

  % Drawing
  \draw (A) -- (B);
  \draw (B) -- (C);
  \draw (C) -- (D);
  \draw (E) -- (F);
  \draw (A) -- (H);
  \draw (F) -- (G);
  \draw[red] (H) -- (G);
  \draw[dashed] (J) -- (P);
  \draw (J) -- (I);
  \draw[dashed] (K) -- (C);
  \draw (E) -- (L);
  \filldraw[dashed, fill=green, fill opacity=0.5] (D) -- (Q) -- (E) -- cycle;
  \filldraw[fill=green, fill opacity=0.5] (L) -- (N) -- (M) -- cycle;
  \draw[dashed] (F) -- (O);
  \draw[dashed] (O) -- (L);
  \draw[dashed] (I) -- (B);
  \filldraw[fill=green, fill opacity=0.5] (B) -- (H) -- (A) -- cycle;
  \draw (D) -- (E);
  \fill[black] (A) circle (1.5pt);
  \fill[black] (B) circle (1.5pt);
  \fill[black] (C) circle (1.5pt);
  \fill[black] (D) circle (1.5pt);
  \fill[black] (E) circle (1.5pt);
  \fill[black] (F) circle (1.5pt);
  \fill[black] (G) circle (1.5pt);
  \node[above right, black] at (G) {$y$};
  \fill[black] (H) circle (1.5pt);
  \node[above left, black] at (H) {$x$};
  \fill[black] (I) circle (1.5pt);
  \fill[black] (J) circle (1.5pt);
  \fill[black] (K) circle (1.5pt);
  \fill[black] (L) circle (1.5pt);
  \fill[black] (O) circle (1.5pt);
  \fill[black] (P) circle (1.5pt);
  \fill[black] (Q) circle (1.5pt);
  \fill[black] (M) circle (1.5pt);
  \fill[black] (N) circle (1.5pt);
  \fill[black] (G) circle (1.5pt);
  \node[above right, black] at (G) {$y$};
  \fill[black] (H) circle (1.5pt);
  \node[above left, black] at (H) {$x$};
\end{tikzpicture}
\caption{
The solid edges form the skeleton of $\X(m,p)$ while the solid and dashed edges form
$\VR_1(n,r)$. 
The edge $(x,y)$ is maximal in $\VR_1(n,r)$ and is not a cut-edge of $\X(m,p)$.}
\label{fig:maximal_edges}
\end{figure}

It remains to show that such an edge lies on a cycle. 
An edge in a graph is a \textit{cut-edge} (or bridge) if deleting it increases the number of connected components.
An edge lies on a cycle if and only if it is not a cut-edge. 
It is enough to show that with high probability $\G(m,p)$ has no cut-edges. 
Since $\G(m,p)\subseteq \VR^{(1)}_1(n,r)$, every cycle in $\G(m,p)$ is also a cycle
in $\VR^{(1)}_1(n,r)$. 
Figure~\ref{fig:maximal_edges} illustrates this situation. 
The following lemma comes from a standard union bound and is proven in Appendix~\ref{app:coupling_common_neigb}.

\begin{restatable}{restatablelemma}{CutEdge} \label{lem:cut_edges_erdos_poisson}
    If $r>\frac{1}{n^{1/2}(\log n)^{1/4}}$ and $p=\min\{1, \frac{r}{\sqrt{d}}\}$,
    then whp $\G(m,p)$ contains no cut-edges.
\end{restatable}

We are now in position to prove the non-vanishing of homology at the relevant scale.

\begin{theorem} \label{thm:non_vanish_to_vanish_lowerside}
Suppose that $\frac{1}{n^{1/2}(\log n)^{1/4}}<r=o\left(\sqrt{\frac{\log n}{n}}\right)$.
Then whp $H_1(\VR_1(n,r)) \neq0$.
\end{theorem}

\begin{proof}
    By Lemma~\ref{lem:maximal_edge_exist_week}, whp there is an
    edge of $\X(m,p)$ that is maximal in $\VR_1(n,r)$. 
    By Lemma~\ref{lem:cut_edges_erdos_poisson}, that edge lies on a cycle of
    $\VR_1(n,r)$. 
    Lemma~\ref{lem:det_non_vanish_upper} then implies that 
    $H_1(\VR_1(n,r))\neq 0$ whp.
\end{proof}

\begin{proof}[Proof of Theorem~\ref{thm:h1_thres}]
If $r=o(n^{-1})$ or $r=\omega\Bigl(\sqrt{\frac{\log n}{n}}\Bigr)$, then Lemma~\ref{lem:first_appear} and Theorem~\ref{thm:nonvanish_to_vanish_upperside} give whp $H_1(\VR_1(n,r))=0$.
Now, suppose that $r=\omega(n^{-1})$ and $r=o\Bigl(\sqrt{\frac{\log n}{n}}\Bigr)$.
By Lemma~\ref{lem:non_vanish_up}, and Theorem~\ref{thm:non_vanish_to_vanish_lowerside}, whp $H_1(\VR_1(n,r))\neq 0$.
\end{proof}

\section{Maximal persistence cycle}\label{sec:max_pers}

Recall that we defined the maximal persistence cycle $M_{\sigma}(n)$ as 
\begin{align*}\label{eq:def_most_pers}
M_{\sigma}(n)= \sup\left\{\frac{s}{r} \mid (r,s) \in B_{\sigma}(n),\ 0<r<s\right\}.
\end{align*}
Here, $B_{\sigma}(n)$ denotes the  persistence barcode of the filtration $\VR_{\sigma}(n,r)$.
Equivalently, if the image of the homomorphism $H_1(\VR_{\sigma}(n,r)) \to H_1(\VR_{\sigma}(n,s))$ is nontrivial, 
then there is a barcode interval $(r,s) \in B_{\sigma}(n)$ with birth time at most $r$ and
death time at least $s$.

\subsection{Proof of Theorem~\ref{thm:sigma_less_max_pers}}

We start by controlling classes born below the scale $n^{-\frac{1}{d}}$ for the geometric filtration $\VR_0(n,r)$.

\begin{restatable}{restatablelemma}{LemGeomShortPers}\label{lem:geom_short_persistence}
For $d\geq 2$,
there exist constants $K_1,K_2>0$ such that whp for every
$0<r\leq(K_1/n)^{1/d}$, the inclusion map induces the zero map
\[
H_1(\VR_0(n,r))
\longrightarrow
H_1(\VR_0(n,rK_2\log n)).
\]
\end{restatable}

The proof is deferred in Appendix~\ref{app:max_pers_compl}, but here is the rough idea. Let $s=(K_1/n)^{1/d}$, where $K_1$ is sufficiently small.
Fix
$\gamma\in H_1(\VR_0(n,r))$ with $0<r\leq s$. 
We show via the first moment method that $\VR_0(n,s)$ has no simple path of length $O(\log n)$ with high probability.
Then every connected component of $\VR_0(n,r)$ has graph diameter $O(\log n)$ and each of them spans a simplex in
$\VR_0(n,K_2r\log n)$ for some constant $K_2>0$. 
Hence, every $1$-cycle at scale $r$ becomes a boundary at scale $K_2r\log n$. 
In particular, $\gamma$ maps to zero in $H_1(\VR_0(n,K_2r\log n))$, which yields Lemma~\ref{lem:geom_short_persistence}.

Now we argue that the homology of the torus $\mathbb{T}^d$ gives rise to a bar of length $\Omega(n^{1/d})$ in the geometric filtration $\VR_0(n,r)$.
Once again, we apply Lemma~\ref{lem:torus_homology} to our scenario ($\sigma=0$) to control the homology class above the scale of order $n^{-1/d}$.

\begin{theorem}\label{thm:classical_vr_torus}
For $d\geq 2$, whp 
$M_0(n)=\Theta(n^{\frac{1}{d}})$.
\end{theorem}

\begin{proof}
Fix $\lambda>\lambda_c$ (the same percolation threshold from before), and set $r=\left(\frac{\lambda}{n}\right)^{1/d}$. 
By Lemma~\ref{lem:torus_homology},
there is a constant $s_0>r$ such that whp the image of the homomorphism 
$H_1(\VR_0(n,2r)) \to H_1(\VR_0(n,\frac{s_0}{2}))$ has dimension at least $d$.
Then whp there is a barcode interval in $B_0(n)$ with persistence at least $\frac{s_0}{4r}$.
Hence, whp
\[
M_0(n) \geq \frac{s_0}{4r} =\frac{s_0n^{\frac{1}{d}}}{4\lambda^{\frac{1}{d}}}=\Omega(n^{\frac{1}{d}}).
\]
Consider a birth time $r$ and death time $s$.
First, suppose that $r\leq \left(\frac{K_1}{n}\right)^{\frac{1}{d}}$.
Then by Lemma~\ref{lem:geom_short_persistence}, no homology class present at $r$ survives until $K_2b \log n$. 
It follows that $\frac{s}{r} \leq K_2 \log n$. 
Now suppose that $r>\left(\frac{K_1}{n}\right)^{\frac{1}{d}}$. 
Again, because $\VR_0(n,\sqrt{d}/2)$ is a simplex, we have $s<\sqrt{d}/2$.
Consequently, 
$\frac{s}{r} \leq \frac{\sqrt d}{2r}\leq \frac{\sqrt d}{2} K_1^{-\frac{1}{d}} n^{\frac{1}{d}}$.
It follows that whp
\[
M_0(n) \leq \max\left \{K_2 \log n, \frac{\sqrt d}{2}K_1^{-\frac{1}{d}} n^{\frac{1}{d}} \right\} =O(n^{\frac{1}{d}}),
\]
where we use that $d$ is a constant.
\end{proof}

Now we can prove Theorem~\ref{thm:sigma_less_max_pers} for $\sigma \in [0,1)$.

\begin{proof}[Proof of Theorem~\ref{thm:sigma_less_max_pers}] 
Let $\sigma \in [0,1)$.
Again we use the interleaving~\eqref{al:interleaving}. 
Consider a bar $(r,s)$ in the geometric barcode $B_0(n)$. 
The interleaving yields a class in the $\sigma$-distorted filtration that survives from $(1+\sigma)r$ to $(1-\sigma)s$. 
Its persistence is therefore at least $\frac{1-\sigma}{1+\sigma}\frac{s}{r}$.
The exact same argument applies for the upper bound.
It follows that
\[
\frac{1-\sigma}{1+\sigma}M_0(n)
\leq M_{\sigma}(n)
\leq
\frac{1+\sigma}{1-\sigma}M_0(n).
\]
Hence, by Theorem~\ref{thm:classical_vr_torus}, we obtain that whp $M_{\sigma}(n)=\Theta(n^{1/d})$.
\end{proof}

\subsection{Proof of Theorem~\ref{thm:max_pers}}
An edge is \emph{persistence maximal} from scale $r$ to scale $s$ if it is  maximal in
$\VR_1(n,r)$ and remains maximal in $\VR_1(n,s)$ (under the canonical coupling).
In what follows, we argue that sufficiently many persistence maximal edges give a persistent homology class.

\begin{lemma}\label{lem:persistent-maximal-edge}
Let $K_1\subseteq K_2$ be simplicial complexes on the same $m$ vertices.
Suppose that $K_1$ contains at least $m$ maximal edges that remain maximal in $K_2$.
Then the inclusion induces a nonzero homomorphism
$H_1(K_1)\longrightarrow H_1(K_2)$.
\end{lemma}

\begin{proof}
    Let $\xi$ be a set of $m$ maximal edges in $K_1$ that are maximal in $K_2$.
    Consider the subgraph $G_\xi$ of $K_1$ formed by the $m$ vertices and the edges in $\xi$. 
    Since $G_\xi$ has $m$ vertices and $m$ edges, it cannot be a forest. 
    Thus, $G_{\xi}$ contains at least one $1$-cycle.
    
    Let $e$ be an edge of $\gamma$.
    Since $e \in \xi$ and is maximal in $K_2$, $e$ does not belong to any $2$-simplex. 
    This means $e$ cannot appear in any $2$-boundary. 
    Therefore, $\gamma$ is not a boundary in either $K_1$ or $K_2$. 
    Hence, the class of $\gamma$ in $H_1(K_1)$ has a nonzero image in $H_1(K_2)$.
\end{proof}

To apply Lemma~\ref{lem:persistent-maximal-edge}, we must find at least $m$ edges that are maximal in $\VR_1(n,r)$ and remain maximal in $\VR_1(n,s)$.
Let $Z(r,s)$ count such persistence maximal edges. 
Since the number of vertices is $m \sim n$ with high probability, it suffices to show that $Z(r,s)$ exceeds $n$. 
The following lemma (proven in Appendix~\ref{app:max_pers_compl}) establishes exactly this.

\begin{restatable}{restatablelemma}{MaxEdgePers}\label{lem:two-scale-edge-count}
Let $0<r<s$ such that $r=\omega(n^{-1})$ and $s=O(n^{-1/2})$. 
Then whp the number of persistence maximal edges satisfies  $Z(r,s)=\Theta(n^2r)$.
\end{restatable}

To establish the upper bound on the maximum persistence $M_1(n)$, 
we identify an early scale $a_n$ and a late scale $b_n$ outside of which the first homology vanishes uniformly. 
It follows that every bar in the barcode $B_1(n)$ is contained within the interval $(a_n, b_n)$. 

While Theorem~\ref{thm:h1_thres} shows that $H_1(\VR_1(n,r)) = 0$ for fixed scales $r$, bounding the bars in $B_1(n)$ requires \emph{uniform} vanishing. 
We choose $a_n$ small enough that $\VR_1(n,a_n)$ is a forest with high probability. 
Because the inclusion $\VR_1(n,r) \subseteq \VR_1(n,a_n)$ for $r \le a_n$ implies $\VR_1(n,r)$ is also a forest, the first homology vanishes uniformly. 

Next, we choose $b_n$ large enough that $H_1(\VR_1(n,b_n)) = 0$. 
To extend this uniformly to all $r \ge b_n$, we couple the complex with an Erd\H{o}s-R\'enyi graph  via Lemma~\ref{lem:coupling_pert_erdos}. 
This coupling ensures that any edge added after scale $b_n$ shares a common neighbor.
By Lemma~\ref{lem:alg_subgroup_hom_reduct}, there is a surjective homomorphism $H_1(\VR_1(n,b_n)) \to H_1(\VR_1(n,r))$. 
Since $H_1(\VR_1(n,b_n))$ is trivial, $H_1(\VR_1(n,r))$ is simultaneously trivial for all $r \ge b_n$. 
From these arguments, we obtain the following lemma (proven explicitly in Appendix~\ref{app:max_pers_compl}).

\begin{restatable}{restatablelemma}{UnifVanish}\label{lem:unif_vanishing}
Let $a_n = o(n^{-1})$ and $b_n = c\sqrt{\frac{\log n}{n}}$ for some $c > \sqrt{2d}$.
Then whp $H_1(\VR_1(n,r)) = 0$ simultaneously for all $r \le a_n$ and all $r \ge b_n$.
\end{restatable}

To prove our result, we apply the preceding lemma with specific pairs of scales.

\begin{proof}[Proof of Theorem~\ref{thm:max_pers}]
Fix $\epsilon \in (0,1)$. 
To prove the lower bound, we choose $r=n^{-1+\frac{\epsilon}{2}}$ and $s=n^{-\frac{1}{2}}$.
Then $nr\to\infty$ and $ns^2=1$, so $n^2r=n^2 n^{-1+\frac{\epsilon}{2}}
=n^{1+\frac{\epsilon}{2}}$.
Therefore, Lemma~\ref{lem:two-scale-edge-count} gives whp $Z(r,s)=\Theta(n^{1+\frac{\epsilon}{2}})$.
Since whp $m=|\mathcal{P}_n|\sim n$, it follows that whp $Z(r,s) \geq m$.
By Lemma~\ref{lem:persistent-maximal-edge}, whp the inclusion induces a nonzero homomorphism $H_1(\VR_1(n,r))\to H_1(\VR_1(n,s))$.
Hence, whp
\[
M_1(n)\ge\frac{s}{r} =n^{\frac{1}{2}-\frac{\epsilon}{2}}\ge n^{\frac{1}{2}-\epsilon}.
\]

To see the upper bound,  we take $a_n=n^{-1-\frac{\epsilon}{2}}$ and $b_n=c\sqrt{\frac{\log n}{n}}$ for some $c>\sqrt{2d}$.
By Lemma~\ref{lem:unif_vanishing}, whp $H_1(\VR_1(n,r))=0$ simultaneously for every $r\leq a_n$ and $s \geq b_n$. 
Then every nonzero homomorphism $H_1(\VR_1(n,r)) \to H_1(\VR_1(n,s))$ satisfies $a_n<r<s<b_n$. 
Hence,
\[
M_1(n)\leq \frac{b_n}{a_n} =c\,n^{\frac{1}{2}+\frac{\epsilon}{2}}\sqrt{\log n}.
\]
Since $c\sqrt{\log n} \leq n^{\frac{\epsilon}{2}}$ for sufficiently large $n$, $M_1(n)\leq n^{\frac{1}{2}+\epsilon}$.
Thus, by combining these two bounds it follows that whp 
$n^{\frac{1}{2}-\epsilon} \leq M_1(n) \leq n^{\frac{1}{2}+\epsilon}$.
Since $\epsilon>0$ is arbitrary, this proves whp $M_1(n)= n^{\frac{1}{2}+o(1)}$.
\end{proof}

\section{Conclusion}
Our study has shown that a moderate distortion suffices to transform a random
geometric model into the Erd\H{o}s-R\'enyi regime, in terms of asymptotic
thresholds. We wonder whether different distortion models or different
geometric setups would result in a similar behavior. A possible variant
is to distort distances normally around the exact distance; the $\sigma$
in our analysis is then replaced with
the width $\omega$ of the Gaussian distribution function.
If set up properly, this variant approaches the geometric model
for $\omega\to 0$ and the Erd\H{o}s-R\'enyi model for $\omega\to\infty$.
However, it seems technically more challenging to analyze such a model,
mostly because of the integral expressions occurring in the analysis.

On the other hand, we see our model not too far from realistic scenarios.
In situations where exact distances between objects cannot be determined
exactly (e.g., because of harsh environmental conditions), the measurements
could be modeled via a distortion with a fixed $\sigma$.
In such a situation, it could also make sense to re-impose the triangle
inequality, that is, turn the dissimarity matrix into a finite metric space,
and study its phase transition behavior. Again, we expect the analysis
to be much more challenging than in our distortion model.

\bibliography{references}

\appendix

\section{Connectivity}\label{app:connectivity}

In this section, we study connectivity of the $\sigma$-distorted Vietoris-Rips graph $\VR^{(1)}_{\sigma}(n,r)$.

\subsection{Proof of~\autoref{thm:sigma_less_thres_conn}}\label{app:sigma_less_thres_conn}

We recall that the interleaving in~\eqref{al:interleaving} is equivalent to the following inclusions on the $1$-skeletons:
\begin{align}\label{al:sigma-graph-sandwich}
\VR^{(1)}_{0}\left(n,\frac{r}{1+\sigma}\right)
\subseteq \VR^{(1)}_{\sigma}(n,r)
\subseteq \VR^{(1)}_{0}\left(n,\frac{r}{1-\sigma}\right).
\end{align}

Using these inclusions, we transfer the classical  connectivity threshold for random geometric graphs~\cite{Penrose2003_rgg} to our setting. 

\ThmConnThresless*

\begin{proof}
We invoke a result of Penrose~\cite[Theorem~13.6]{Penrose2003_rgg} for the random geometric graph $\VR^{(1)}_{0}(n,r)$, which states that
\[
\Prob\bigl(
\VR^{(1)}_{0}(n,r)\text{ is connected}
\bigr)
\longrightarrow
\begin{cases}
0, & nv_dr^d-\log n\to-\infty,\\
1, & nv_dr^d-\log n\to+\infty,
\end{cases}
\]
where $v_d$ is the volume of the unit ball in $\mathbb R^d$.

First, suppose that $r=o((\frac{\log n}{n})^{1/d})$.
Since $\sigma<1$ is fixed, we have 
$
nv_d\left(\frac{r}{1-\sigma}\right)^d=o(\log n).
$
By Penrose's theorem, the graph $\VR^{(1)}_{0}\left(n,\frac{r}{1-\sigma}\right)$ is disconnected whp.
Therefore, the second inclusion in~\eqref{al:sigma-graph-sandwich} guarantees that $\VR^{(1)}_{\sigma}(n,r)$ is also disconnected whp.

Now, suppose that $r=\omega((\frac{\log n}{n})^{1/d})$. 
We then have
$
nv_d\left(\frac{r}{1+\sigma}\right)^d
=\omega(\log n).
$
Applying Penrose's theorem again, the graph $\VR^{(1)}_{0}\left(n,\frac{r}{1+\sigma}\right)$ is connected whp. 
By the first inclusion in~\eqref{al:sigma-graph-sandwich}, it follows that
$\VR^{(1)}_{\sigma}(n,r)$ is connected whp.
\end{proof}

We remark that a sharp connectivity threshold for $\sigma \in [0,1)$ could be obtained by adapting the approach of Penrose~\cite{Penrose2016_Soft} for soft random geometric graphs to the torus.
However, doing so requires significant technical effors and is outside of the scope of this paper. Instead, our main interest lies in the sharp connectivity threshold for the case $\sigma=1$.
In this case, Penrose's results~\cite{Penrose2016_Soft} do not apply directly, because our connection probability function does not satisfy the required exponential decay conditions.

\subsection{Proof of~\autoref{thm:conn_thres}}\label{app:coon_thres}

Let $d\geq2$ and let $\mathcal P_n$ be a Poisson point process
of intensity $n$ on the torus $(\mathbb{T}^d, \rho)$, where $\rho$ is the toroidal metric on $\mathbb{T}^d$. 
Fix $r \geq 0$.
Conditional on $\mathcal{P}_n$, any pair of points $x,y \in \mathcal{P}_n$ form an edge independently with probability 
\[
 \phi_r(x,y)=\min\left\{1,\frac{r}{2\rho(x,y)}\right\}.
\]

The next lemma shows that the isolated vertices only disappear at $\frac{\log n}{n}$.

\begin{lemma}\label{lem:ppp-isolates}Let $c_d=\frac12\int_{\mathbb{T}^d}\frac{dx}{\rho(0,x)}$ and let $r$ satisfy $c_dnr=\log n+a(n)$.
Let $I_n$ be the number of isolated vertices in the graph $\VR^{(1)}_1(n,r)$.
\begin{enumerate}
    \item If $a(n)\to c\in\mathbb R$, then $I_n\xrightarrow{d}\operatorname{Poi}(e^{-c})$ (where $\xrightarrow{d}$ denotes convergence in distribution).
    \item Moreover, $\Prob(I_n \geq 1)\to1$ if $a(n)\to-\infty$, and $\Prob(I_n=0)\to1$ if $a(n)\to+\infty$.
\end{enumerate}

\end{lemma}

\begin{proof}
Let $k\ge1$ and $\mathbf x=(x_1,\ldots,x_k)$. We define
\[
 \Psi_k(\mathbf x)=\prod_{i<j}(1-\phi_r(x_i,x_j)),\quad 
 Q_k(\mathbf x)=\int_{\mathbb T^d}
 \left(1-\prod_{i=1}^k(1-\phi_r(x_i,y))\right)dy.
\]
Given $k$ points at positions $\mathbf{x}$,
the probability that no edge  between them is $\Psi_k(\mathbf x)$.
Moreover, the probability that these $k$ points share no edges with any of the remaining points of $\mathcal{P}_n$ is exactly $e^{-nQ_k}$.
Thus, the $k$-th factorial moment $\Exp((I_n)_k) = \Exp(I_n(I_n-1)\cdots(I_n-k+1))$ is
\begin{align}\label{al:ppp-factorial}
 \Exp(I_n)_k=n^k\int_{(\mathbb T^d)^k}
       \Psi_k(\mathbf x)e^{-nQ_k(\mathbf x)}\ d\mathbf x.
\end{align}
Let 
$\lambda(r)=\int_{\mathbb T^d}\phi_r(0,y) dy$ and 
$\beta(r)=\int_{\mathbb T^d}\phi_r(0,y)^2 dy$.

One can show via elementary calculations and the Cauchy-Schwarz inequality the bounds
\begin{align}\label{al:Psi_Q}
 k\lambda-\binom{k}{2}\beta\le Q_k\le k\lambda ,\qquad
 1-\binom{k}{2}\lambda\le\int\Psi_k\,d\mathbf x\le1.
\end{align}
Applying these bounds to~\eqref{al:ppp-factorial}, we obtain
\begin{align}\label{al:ppp_momentbound}
 \left(1-\binom{k}{2}\lambda\right)(ne^{-n\lambda})^k
 \le\Exp(I_n)_k\le
 e^{n\binom{k}{2}\beta}(ne^{-n\lambda})^k.
\end{align}
By translation invariance and direct integration, we have
\begin{align}\label{al:ppp-basic}
 \lambda(r)=c_dr-\frac{v_d}{2^d(d-1)}r^d,\qquad
 \beta(r)=\begin{cases}
 O(r^2\log(1/r)),&d=2,\\
 O(r^2),&d\ge3.
 \end{cases}
\end{align}
In our regime, $r=O(\log n/n)$. This implies that $n\lambda(r)=c_dnr+o(1)$ and $n\beta(r)=o(1)$.
It follows from these bounds and \eqref{al:ppp_momentbound} that
\[ 
\Exp(I_n)_k=(1+o(1))(ne^{-n\lambda})^k.
\]
In particular, since $c_dnr = \log n +a(n)$, the expected number of isolated vertices is  
\[ \Exp(I_n)=(1+o(1))ne^{-n\lambda}=(1+o(1))e^{-a(n)+o(1)}.\]  
We now establish the three threshold regimes.

If $a(n)\to c\in\mathbb R$, then for every fixed integer $k\geq 1$, the $k$-th factorial moment converges: $\Exp((I_n)_k) \to (e^{-c})^k$.
By the method of moments, $I_n$ converges in distribution to $\mathrm{Poi}(e^{-c})$, which we write as.

Suppose that $a(n)\to +\infty$. 
Then $\Exp(I_n)=e^{-a(n)+o(1)}=o(1)$. 
By Markov's inequality~\cite[Lemma~20.1]{frieze_2016_introduction}, we immediately have  
$\Prob(I_n\geq 1)\leq \Exp(I_n)=o(1)$, so that $\Prob(I_n=0) \to 1$.

Finally, suppose that $a(n)\to-\infty$. Then  $\Exp(I_n)=e^{-a(n)+o(1)}=\omega(1)$.
Using the second factorial moment $\Exp(I_n(I_n-1))=(1+o(1))(\Exp(I_n))^2$, the variance satisfies
\[
 \frac{\Var(I_n)}{(\Exp(I_n))^2}
 =\frac{\Exp(I_n(I_n-1))+\Exp(I_n)-(\Exp(I_n))^2}{(\Exp(I_n)^2)}=\frac{1}{\Exp(I_n)}+o(1)=o(1).
\]
By Chebyshev's inequality~\cite[Lemma~20.3]{frieze_2016_introduction}, for every $\epsilon>0$,
\[
\Prob\left(\left|\frac{I_n}{\Exp(I_n)}-1\right| \geq \epsilon\right) \leq \frac{\Var(I_n)}{\epsilon^2 (\Exp(I_n))^2}=o(1).
\]
Therefore, $\frac{I_n}{\Exp(I_n)}\to1$ with high probability, and hence $\Prob(I_n\geq 1)\to1$.
\end{proof}

We now show that there are no connected components of size between $2$ and $\frac{m}{2}$ at the critical threshold $\frac{\log n}{n}$.

\begin{lemma}\label{lem:ppp-connect-components}
Let $C_k$ denote the number of connected components with exactly $k$ vertices in $\VR^{(1)}_1(n,r)$.
Suppose that  $c_dnr=\log n+a(n)$ with $a(n)=o(\log n)$. 
Then, conditional on $|\mathcal{P}_n|=m$, 
we have $\sum_{k=2}^{m/2} \Exp(C_k) = o(1)$.
\end{lemma}

\begin{proof}
Let $\mathbf x=(x_1,\ldots,x_k)$.
Let $\tau_k(\mathbf x)$ denote the
probability that the induced graph on these $k$ points is connected.
Let $\eta_k(\mathbf x)=1-Q_k(\mathbf x)$ denote the probability that a typical point $y \in \mathbb{T}^d$ does not share and edge with any of the $k$ points in $\mathbf x$.
The expected number of components of size $k$ is given by  
\begin{align*}%\label{eq:ppp-connect-comp-count}
 \Exp(C_k) = \binom mk\int_{(\mathbb T^d)^k}
 \tau_k(\mathbf x)\eta_k(\mathbf x)^{m-k}\,d\mathbf x 
 \leq  \binom mk\int_{(\mathbb T^d)^k}
 \tau_k(\mathbf x) e^{-(m-k)Q_k(\mathbf x)}\,d\mathbf x .
\end{align*}

Every connected graph contains a spanning tree, and Cayley's formula states that there are $k^{k-2}$ labelled trees on $k$ vertices.
By a union bound over all such trees,
\begin{align}\label{al:ppp-connect-tree}
 \int\tau_k(\mathbf x)\,d\mathbf x
 \le\sum_T\int\prod_{\{i,j\}\in E(T)}
 \phi_r(x_i,x_j)\,d\mathbf x
 =k^{k-2}\lambda^{k-1}.
\end{align}
Suppose that $k\ge2$ is a fixed integer. 
The lower bound for $Q_k$ in~\eqref{al:Psi_Q} alongside~\eqref{al:ppp-connect-tree} yield
\begin{align*}%\label{al:ppp-connect-fixed-comp}
 \Exp (C_k )
 \le\binom mk k^{k-2}\lambda^{k-1}
 e^{-(m-k)(k\lambda -\binom{k}{2}\beta)}
 =O \left(\frac{(\log n)^{k-1}}{n^{k-1}}\right)=o(1).
\end{align*}
The two last bounds hold due to the estimate in~\eqref{al:ppp-basic}.

Next, suppose that $2 \leq k \leq \frac{m}{2}$.
Recall that the torus $\mathbb T^d$ has diameter $\frac{\sqrt d}{2}$.
Thus, for any $x \neq y \in \mathbb T^d $, the edge probability satisfies  $\phi_r(x,y)\ge r/\sqrt d$ for sufficiently large $n$.
Consequently, the probability that a point $y$ fails to connect all $k$ points is bounded by 
\[ 
\eta_k(\mathbf x)\le(1-r/\sqrt d)^k\le e^{-kr/\sqrt d}.
\]
Using the standard bound $\binom{m}{k} \le (em/k)^k$ and the fact that $m-k \ge m/2$, it holds that
\begin{align}\label{al:ppp-connect-large-comp}
 \Exp (C_k ) \le \left(\frac{em}{k}\right)^k k^{k-2} \lambda^{k-1} e^{-(m-k)kr/\sqrt d}
 \le\frac{1}{k^2\lambda}
 \left(em\lambda e^{-mr/(2\sqrt d)}\right)^k.
\end{align}
Noting that $m=(1+o(1))n$ and $c_d nr = \log n+a(n)$, we define 
$\gamma=\frac{1}{4c_d\sqrt d}>0$.
This allows us to bound $e^{-mr/(2\sqrt d)} \le n^{-2\gamma + o(1)}$, and it follows that 
\begin{align}\label{al:ppp-connect-large-comp-2}
   \Exp(C_k) \le Cn\left(C\log n\,n^{-\gamma}\right)^k,
\end{align}
where $C$ is a constant independent of $m,k$, and $n$.

Finally, let $K>1/\gamma$ be a fixed integer.
For $k \geq K$, the summation over $K\le k\le m/2$ of~\eqref{al:ppp-connect-large-comp-2} is bounded by $O(n \cdot n^{-K\gamma + o(1)}) = o(1)$.
Also, the finite sum $\sum_{k=2}^{K-1} \Exp(C_k)$ is also $o(1)$.
Therefore, $\sum_{k=2}^{m/2} \Exp(C_k) = o(1)$.
\end{proof}

\ThmConnThres*

\begin{proof}
    Let $m=|\mathcal{P}_n|$.
    The graph $\VR^{(1)}_1(n,r)$ is disconnected if and only if it has a connected component of size $k \leq m/2$. 
    By a union bound and Markov's inequality~\cite[Lemma~20.1]{frieze_2016_introduction},
    \[
    \begin{aligned}
        \Prob(\VR^{(1)}_1(n,r)\text{ is disconnected}) 
        \leq  \Prob(I_n \geq 1)+ \sum_{k=2}^{m/2}\Exp(C_k).
    \end{aligned}
    \]
    By Lemma~\ref{lem:ppp-connect-components}, we have $\sum_{k=2}^{m/2} \Exp(C_k) = o(1)$.
    Then the probability that the graph is disconnected is $\Prob(I_n \geq 1)+o(1)$. 
    Equivalently, $\Prob(\VR^{(1)}_1(n,r)\text{ is connected})= \Prob(I_n = 0)+o(1)$, so the final obstacle to connectedness is the existence of isolated vertices.
    We now use Lemma~\ref{lem:ppp-isolates} for the different regimes.

    If  $a(n) \to -\infty$, then $\Prob(I_n \geq 1) \to 1$, so $\VR^{(1)}_1(n,r)$  is disconnected with high probability.

    If $a(n) \to +\infty$, then $\Prob(I_n \geq 1) \to 0$ and $\VR^{(1)}_1(n,r)$ is connected with high probability.

    If $a(n) \to c \in \mathbb R $, then $I_n \xrightarrow{d} \operatorname{Poi}(e^{-c})$. 
    The probability that $\VR^{(1)}_1(n,r)$ is \emph{connected} is therefore $1 - \Prob(I_n \geq  1) + o(1) = \Prob(I_n = 0) + o(1) \to e^{-e^{-c}}$. 
\end{proof}

\section{Complement proof for the threshold homology}

\subparagraph{Campbell-Mecke Lemma.} \label{app:meckes_formula}
We  will use the following form of the Campbell-Mecke Lemma~\cite[Theorem~4.1]{Penrose_last2017lectures} to compute expectations and variances for Poisson point processes.

%----------------------------Modified ---------------------------
\begin{lemma}
\label{lem:campbell-mecke}
Let $\mathcal P_n$ be a homogeneous Poisson point process
of intensity $n$ on $\mathbb T^d$.
Let $A(S, P)$ be a measurable event for finite subset $S,P\subset \mathbb T^d$.
Fix an integer $k\ge 1$, and let 
$S_k=\sum_{\substack{S\subset\mathcal P_n,\ |S|=k}} \mathbf 1_{A(S,\mathcal P_n)}$
be the number of $k$-element subsets of $\mathcal{P}_n$ that satisfy $A$.

\begin{enumerate}
\item 
For every $X=\{x_1,\ldots,x_k\} \subset \mathbb{T}^d$, the expectation is
\begin{equation}
\label{eq:campbell-first}
\Exp(S_k) =\frac{n^k}{k!} \int_{(\mathbb T^d)^k} \Prob\bigl(A(X ,\mathcal P_n \cup X)\bigr) \,d\mathbf x.
\end{equation}

\item 
Moreover, for each $0 \le j \le k$, let
$
S_{k,j} = \sum_{X, Y \subset \mathcal{P}_n, \ |X|=|Y|=k,\; |X \cap Y|=j} \mathbf{1}_{A(X,\mathcal P_n)} \mathbf{1}_{A(Y,\mathcal P_n)}
$
be the contribution to $S_k^2$ from  pairs of $k$-element subsets sharing exactly $j$ points. 
Then
\begin{equation}
\label{eq:campbell-second}
\Exp(S_{k,j})
=
\frac{n^{2k-j}}{j!((k-j)!)^2}
\int_{(\mathbb T^d)^{2k-j}}
\Prob\Bigl(
A(X,\mathcal P_n\cup Y\setminus X) \cap A(Y,\mathcal P_n\cup X\setminus Y)
\Bigr)
\,d\mathbf x,
\end{equation}
where $|X|=|Y|=k$ and $|X \cap Y|=j$ both satisfy $A$.
\end{enumerate}
\end{lemma}
We will often (but not exclusively) apply the lemma in the scenario where $A$ is an event that depends only on the $k$ points of $\mathbb{T}^d$, (not on the remaining points) and the probability that a $k$-tuple satisfies $A$ is uniformly upper-bounded by $p_k$. 
Then we have
\begin{equation*}
%\label{eq:campbell-first}
\Exp(S_k) = \frac{n^k}{k!} p_k.
\end{equation*}

\label{app:complement_hom_thres}
We provide the omitted proof for the homology threshold analysis from Section~\ref{sec:thres_hom}.
\LemSigmaLessOneHom*

\begin{proof} 
By construction, an edge in $\VR_{\sigma}(n,r)$ has geometric length of at most $R=r/(1-\sigma)$. 
Let $C_4$ count the number of connected induced subgraphs of size $4$ in $\VR_{\sigma}(n,r)$. 
Since there are $16$ labelled trees on four vertices,
these form a connected component with probability at most $16(v_dR^d)^3$.
Then \eqref{eq:campbell-first} from Lemma~\ref{lem:campbell-mecke} yields
\[
\Exp (C_4)\leq \frac{16n^4}{4!}(v_dR^d)^3=O(n^4r^{3d}).
\]
If $r=o(n^{-\frac{4}{3d}})$, we have $\Exp(C_4)=o(1)$, and Markov's inequality~\cite[Lemma~20.1]{frieze_2016_introduction} implies $\Prob(C_4 \geq 1)=o(1)$.
Since non-trivial cycles require at least four vertices, $H_1(\VR_{\sigma}(n,r))=0$ with high probability.

Next assume $r=\omega(n^{-\frac{4}{3d}})$.
We now adapt a four-cycle argument of Kahle~\cite{Kahle2011_RandomGeomComp}, taking into account the distorted metric.
Let $a$ be a constant such that $\frac{1}{\sqrt2(1+\sigma)}<a<\frac{1}{1+\sigma}$.
We consider four balls $B_i$, $i=1,2,3,4$ of small radius $\eta r$ centered at the corners of a square of side $ar$.
For any four points picked one from each ball, adjacent distances are at most $ar + 2\eta r \leq \frac{r}{1+\sigma}$.
These points form a cycle whose four edges are present with probability $1$. 
Diagonal distances are at least $\sqrt{2}ar - 2\eta r > \frac{r}{1+\sigma}$, so both diagonals are absent with a constant probability $p_\sigma > 0$.

Now we choose $L=L(d,\sigma)$ so that these balls lie inside a cube $Q$ of
side $Lr$.
Let $E_Q$ be the event that each of $B_i$ contains
exactly one point of $\mathcal{P}_n$, the rest of $Q$ is empty, and both
diagonals are absent. 
Because $|B_i \cap \mathcal{P}_n|$ are independent for $i=1,2,3,4$, we obtain 
\[
\begin{aligned}
\Prob(E_Q) &\geq p_\sigma \left(nv_d(\eta r)^d e^{-nv_d(\eta r)^d}\right)^4
e^{-n((Lr)^d-4v_d(\eta r)^d)}\\
&=p_\sigma(nv_d\eta^dr^d)^4e^{-nL^dr^d}.
\end{aligned}
\]
Since $nr^d=O(1)$, there exists a constant $c>0$ such that  $\Prob(E_Q)\geq c(nr^d)^4$.
There are at least $c'r^{-d}$ disjoint cubes, and associated events on them are independent.
Then the probability that no such cycle occurs is
\[
\left(1 - c(nr^d)^4\right)^{c'r^{-d}} \leq \exp\bigl(-c''n^4r^{3d}\bigr)=o(1).
\]
The last estimate holds because $r=\omega(n^{-\frac{4}{3d}})$.
Thus, an empty $4$-cycle appears with high probability.
Hence, $H_1(\VR_{\sigma}(n,r)) \neq 0$ with high probability.
\end{proof}

\subparagraph{Edge and triangle and cycle count for $\sigma=1$.}\label{app:edge_tri_cycle}
We show that the number of edges dominates the combined contribution of vertices and triangles.
Recall that $\mathcal{P}_n$ is a Poisson point process with intensity $n$ on the torus $(\mathbb{T}^d,\rho)$, where $\rho$ is the toroidal metric. 
For any $x, y\in \mathbb{T}^d$, the pair $(x,y)$ forms an edge with probability 
$\phi_r(x,y)=\min\{1, \frac{r}{2 \rho(x,y)}\}$.

\begin{lemma}\label{lem:num_edges_concent} Let $d \geq 2$ and $r=\omega(n^{-1})$.
  Let $c_d = \frac{1}{2}\int_{\mathbb{T}^d} \frac{1}{\rho(0,x)}dx$ be a constant.
  Let $f_1$ denote the number of edges in $\VR_1(n,r)$. 
  Then
  $f_1 = \bigl(\frac{c_d}{2}+o(1)\bigr)n^2r$ with high probability.
\end{lemma}

\begin{proof}
For distinct $x,y \in \mathbb{T}^d$, 
let $A(\{x,y\},\mathcal P_n)$ denote the event that the unordered pair $\{x,y\}$ forms an edge which occurs with probability $\phi_r(x,y)$.
We write 
$f_1=\sum_{X\subset \mathcal P_n, |X|=2} \mathbf 1_{A(X,\mathcal P_n)}$.
By   Lemma~\ref{lem:campbell-mecke} and translation invariance, we have 
\begin{align}
\Exp(f_1) &= \frac{n^2}{2} \int_{(\mathbb T^d)^2} \phi_r(x,y)\,dx\,dy = \frac{n^2}{2} \int_{\mathbb T^d} \phi_r(0,z)\,dz.
\nonumber
\end{align}
Define $\lambda(r):=\int_{\mathbb T^d} \phi_r(0,z)\,dz$.
We claim that $\Exp(f_1) = \frac{n^2}{2}\lambda(r)= \left(\frac{c_d}{2}+o(1)\right)n^2r$.
Indeed, note that 
$
0\leq \frac{\phi_r(0,z)}{r} \leq \frac{1}{2\rho(0,z)}
$
and 
$\frac{\phi_r(0,z)}{r} \longrightarrow \frac{1}{2\rho(0,z)}$
for every $z\neq 0$. 
Since $d\geq 2$, the function
$z\mapsto \frac{1}{\rho(0,z)}$
is integrable on $\mathbb T^d$.
Hence, by the dominated convergence theorem,
\[
\frac{\lambda(r)}{r}=
\int_{\mathbb T^d}\frac{\phi_r(0,z)}{r}\,dz
\longrightarrow \frac12\int_{\mathbb T^d}\frac{1}{\rho(0,z)}\,dz
=c_d.
\]
Hence, $\lambda(r)=(c_d+o(1))r$. Therefore, $\Exp(f_1)=\frac{n^2}{2}\lambda(r)= \left(\frac{c_d}{2}+o(1)\right)n^2r$, and in particular, $\Exp(f_1)=\Theta(n^2r)$.

Now we expand the second moment as  $\Exp(f_1^2) = M_2+M_1+M_0$, where $M_j$ denotes the contribution from pairs of edges that share $j$ vertices.
Let $(x,y)$ and $(u,v)$ be two candidate edges. 
To simplify, we may assume by translation invariance that $y$ is located at the origin $0$.

\noindent
\textbf{Case $j=2$:} The two edges coincide, their contribution is exactly the expectation $M_2=\Exp(f_1)$.

\noindent
\textbf{Case $j=1$:} The edges share one vertex $y=u$.
By   Lemma~\ref{lem:campbell-mecke} and Fubini's theorem, we have 
\begin{align*}
M_1 &= n^3 \int_{(\mathbb{T}^d)^2} \phi_r(x,0)\phi_r(x,v)dx\,dv =n^3\lambda^2(r).
\end{align*}

\noindent
\textbf{Case $j=0$:} The two edges are disjoint. It is easy to see by independence that $M_0=(\Exp(f_1))^2$. \newline 
Since $\lambda(r)=\Theta(r)$, these bounds gives the variance as
\[ 
\Var(f_1) =\Exp(f_1^2)-(\Exp(f_1))^2 =  \frac{n^2}{2}\lambda(r)+n^3\lambda(r)^2=O(n^2r+n^3r^2).
\]
Let $\epsilon>0$.
Since $nr=\omega(1)$, Chebyshev's inequality~\cite[Lemma~20.3]{frieze_2016_introduction} yields
\[
\Prob\left(\left|\frac{f_1}{\Exp(f_1)}-1\right| \geq \epsilon\right) \leq \frac{\Var(f_1)}{\epsilon^2 (\Exp(f_1))^2}=O\left( \frac1{n^2r}+\frac{1}{n} \right)=o(1).
\]
It follows that $ \frac{f_1}{\mathbb \Exp(f_1)} \xrightarrow{d}1$. 
Equivalently, 
$f_1= \left( \frac{c_d}{2}+o(1) \right)n^2r$ with high probability.
\end{proof}

The proof for  counting triangles follows the same approach as Lemma~\ref{lem:num_edges_concent}.
We provide only the essential estimates to avoid repeating identical arguments.
\begin{lemma}\label{lem:num_tri_concent} Let $d \geq 2$ and $r=\omega(n^{-1})$.
    Let $f_2$ denote the number of triangles in  $\VR_1(n,r)$. 
    Then $f_2 = \Bigl(\frac{c'_d}{6}+o(1)\Bigr)n^3r^3$ with high probability, where
    $
    c'_d=\frac{1}{6}\int_{(\mathbb{T}^d)^2} \frac{1}{\rho(0,x) \rho(x,y)\rho(y,0)}dxdy
    $
    is a constant depending only on $d$.
\end{lemma}

\begin{proof}
Let $A(\{x,y,z\},\mathcal P_n)$ denote the event that the unordered triple $\{x,y,z\}$ forms a triangle in $\VR_1(n,r)$. So $f_2$ counts such a triples. 
Set 
$ \nu(r) = \int_{(\mathbb{T}^d)^2} \phi_r(x)\phi_r(y)\phi_r(x-y) dx dy$.
By Lemma~\ref{lem:campbell-mecke}, the expected number of triangles is 
\begin{align*}
\Exp(f_2) &= \frac{n^3}{6} \int_{(\mathbb{T}^d)^3} \phi_r(x,y)\phi_r(x,z)\phi_r(y,z) dx dy dz
\nonumber = \frac{n^3}{6}\nu(r).
\end{align*}
We claim that  $\Exp(f_2) = \left( \frac{c'_d}{6}+o(1) \right)n^3r^3$.
To see this, note that 
\[ \frac{\nu(r)}{r^3} =
\int_{(\mathbb T^d)^2} \frac{\phi_r(0,x)}{r} \frac{\phi_r(0,y)}{r} \frac{\phi_r(0,x-y)}{r} dx dy.
\]
The integrand is dominated by $ g(x)g(y)g(x-y)$,
 where $g(z)=\frac{1}{2\rho(0,z)}$.
 By translation invariance, $c'_d=\int_{(\mathbb{T}^d)^2} g(x)g(y)g(x-y) dx dy$ and this integral is finite.
Again, the dominated convergence theorem yields $\nu(r)=(c'_d+o(1))r^3$. 

We write $\Exp(f_2^2) = M_0+M_1+M_2+M_3$ where $M_j$ denote the contribution from pairs of triangles that shares $j$ common vertices. By Lemma~\ref{lem:campbell-mecke} and considering these overlaps configurations, we obtain the following estimates: $ M_3=\Exp(f_2)$, $M_2=O(n^4r^5)$, $M_1=O(n^5r^6)$, and $M_0=(\Exp(f_2))^2$. 
The results then follow from Chebyshev's inequality~\cite[Lemma~20.3]{frieze_2016_introduction}.
\end{proof}

\LemCycle*
\begin{proof}
Let $\mathbf x=(x_1,\ldots,x_\ell,x_{\ell+1})$ (with $x_{\ell+1}=x_1$) be an ordering of vertices in $\VR^{(1)}_1(n,r)$.
The conditional probability of inducing a cycle in that order is
\[
 \prod_{i=1}^{\ell}\phi_r(x_i,x_{i+1})
 \prod_{\substack{1\le i<j\le\ell\\
                \{i,j\}\notin E(C_\ell)}} \bigl(1-\phi_r(x_i,x_j)\bigr).
\]
Now write $g(w)=\frac{1}{2\rho(0,w)}$ for $w \neq 0$.
Since $\phi_r(x,y)\le r g(y-x)$ and $1-\phi_r(x_i,x_j) \leq 1$,
by Lemma~\ref{lem:campbell-mecke}, the expected number of such cycles is
\[
\begin{aligned}
 \Exp(Z_{\ell,r})
 &\leq \frac{n^\ell}{\ell} \int_{(\mathbb T^d)^\ell}
     \prod_{i=1}^\ell\phi_r(x_i,x_{i+1})
     \prod_{\substack{i<j\\\{i,j\}\notin E(C_\ell)}}
        \bigl(1-\phi_r(x_i,x_j)\bigr)
     \,d\mathbf x \notag\\
 &\le \frac{(nr)^\ell}{\ell}
    \int_{(\mathbb T^d)^\ell}
       \prod_{i=1}^\ell g(x_{i+1}-x_i)\,d\mathbf x.
 \label{eq:appendix-induced-cycle-Mecke}
\end{aligned}
\]
Now, we set  
$R:=\prod_{i=4}^\ell g(x_{i+1}-x_i)$ and 
\[
I_\ell = \int_{(\mathbb{T}^d)^\ell} \prod_{i=1}^\ell g(x_{i+1}-x_i)\,d\mathbf{x}
 = \int_{(\mathbb{T}^d)^\ell}  g(x_2-x_1)g(x_3-x_4)g(x_4-x_3)R \,d\mathbf{x}.
\]
so that 
$\Exp(Z_{\ell,r}) \leq \frac{(nr)^\ell}{\ell}\,I_\ell$.

It remains for us to bound $I_\ell$.
First, note that for any $a,b,c \ge 0$, by the AM--GM inequality,
\[
  abc = \bigl((ab)^{3/2}(bc)^{3/2}(ca)^{3/2}\bigr)^{1/3}
      \le \frac{1}{3}\bigl((ab)^{3/2} + (bc)^{3/2} + (ca)^{3/2}\bigr).
\]
We apply this with $a=g(x_2-x_1)$, $b=g(x_3-x_2)$, and $c=g(x_4-x_3)$.
We then obtain the bound $I_{\ell} \leq \frac{1}{3}(J_1 + J_2 + J_3)$, where
$J_1= \int_{(\mathbb{T}^d)^\ell} a^{3/2}b^{3/2} Rd\mathbf{x}$, $J_2= \int_{(\mathbb{T}^d)^\ell} b^{3/2}c^{3/2} Rd\mathbf{x}$ and $J_3= \int_{(\mathbb{T}^d)^\ell} a^{3/2}c^{3/2} Rd\mathbf{x}$.
By translation invariance and symmetry of $g$, we have 
\[
  J_1 = J_2 = J_3
  = \biggl(\int_{\mathbb{T}^d} g(u)^{3/2}\,du\biggr)^2
    \biggl(\int_{\mathbb{T}^d} g(u)\,du\biggr)^{\ell-3}
  = \|g\|_{3/2}^3 \|g\|_1^{\ell-3}.
\]
For every $d \ge 2$, we set $C_d := \|g\|_{3/2}$ and one can check that $\|g\|_1 \le \|g\|_{3/2} < \infty$.
It follows that $I_\ell \le C_d^\ell$.
Hence, the expected number of cycles satisfies 
$\Exp(Z_{\ell,r}) \le \frac{(C_d nr)^\ell}{\ell}$.
\end{proof}

\subparagraph{Coupling and common neighbors estimates}\label{app:coupling_common_neigb}
\Coupling*
\begin{proof}
Let $m=|\mathcal P_n|$. 
Since the diameter of $(\mathbb T^d,\rho)$ is $\sqrt d/2$, the edge probability satisfies
\begin{align*}%\label{al:edge_prob_bound}
\phi_r(x_i,x_j) := \min \left\{ 1, \frac{r}{2 \rho(x_i,x_j) }\right\} \geq  \min \left\{1, \frac{r}{\sqrt{d}} \right\}=p.
\end{align*}
Let $u_{ij}$ be independent uniform random variables on $[0,1]$ for every $1\leq i<j\leq m$.
We construct the edge set $E_1$ for $\VR^{(1)}_1(n,r)$ and $E_2$ for $\G(m,p)$ as
\[
E_1=\{(x_i,x_j) \in \mathcal{P}_n \mid u_{ij} \leq \phi_r(x_i,x_j)\} \quad \text{ and } \quad E_2=\{ (i,j) \mid  u_{ij} \leq p\}.
\]
By definition, both graphs have their respective required distributions.
Finally, since $p\leq\phi_r(x_i,x_j)$, $u_{ij} \leq p$ implies $u_{ij}\leq\phi_r(x_i,x_j)$ for every $1\leq i<j\leq m$.
Therefore, the edge set satisfies $E_2 \subseteq E_1$.
Hence, $\G(m,p)$ is a subgraph of $\VR^{(1)}_1(n,r)$ almost surely.
\end{proof}

\LemComNeighb*
\begin{proof}
Let $x,y\in \mathbb T^d$ and $A(\{x,y\},\mathcal P_n)$ denote the event that $\{x,y\}$ is an edge of $\VR_1(n,r)\setminus \X(m,p)$  that has no common neighbor in $\X(m,p)$.
The probability that a fixed $\{x,y\}$ forms an edge of $\VR_1(n,r)$ but not of $\X(m,p)$ is $\phi_r(x,y)-p$. 
Also, the set of common neighbors of $x$ and $y$ in $\X(m,p)$ is Poisson with intensity $np^2$.
These two events are independent.
Let $Z=\sum_{X\subset \mathcal P_n, |X|=2} \mathbf 1_{A(X, \mathcal P_n)}$
By Lemma~\ref{lem:campbell-mecke}, the expected value of $Z$ is
   \[
   \begin{aligned}
    \Exp(Z) &= \frac{n^2}{2} \int_{(\mathbb{T}^d)^2}(\phi_r(x,y) -p)e^{-np^2}dx\, dy 
     = O(n^2r e^{-np^2}).
     \end{aligned}
    \]
The last bound follows because $\int_{(\mathbb{T}^d)^2}\phi_r(x,y)dxdy=O(r)$ for every $d\geq2$.

If $r\geq\sqrt d$, then $p=1$ and $\X(m,p)=VR_1(n,r)$.
Otherwise, we have $p=r/\sqrt d$. 
Let $r_0=\epsilon\sqrt{\log n/n}$.
Since the function $t\mapsto t e^{-nt^2/d}$ is decreasing for $t\geq r_0$  and $\epsilon>\sqrt{3d/2}$, it follows that
\[
\Exp(Z)=O\left(n^2r_0e^{-\frac{nr_0^2}{d}}\right) =O\!\left(\sqrt{\log n}\,n^{\frac{3}{2}-\frac{\epsilon^2}{d}}\right)=o(1).
\]
Markov's inequality~\cite[Lemma~20.1]{frieze_2016_introduction} then implies $\Prob(Z>0)=o(1)$.
Thus, every edge of $\VR_1(n,r)\setminus \X(m,p)$ has a common neighbor in $\X(m,p)$  with high probability.
\end{proof}

The classical Erd\H{o}s-R\'enyi connectivity threshold implies that $G(m,p)$ has no cut-edges with high probability whenever $mp/\log m\to\infty$ \cite[Theorem~4.3]{frieze_2016_introduction}.
Lemma~\ref{lem:cut_edges_erdos_poisson} establishes the corresponding statement for the coupled graph with a Poisson number of vertices.
\CutEdge*
\begin{proof}
Let $m=|\mathcal{P}_n|$. Since $m \sim \mathrm{Poi}(n)$, we have $\Prob(n/2\leq m \leq2n)=1-o(1)$.
If $m\in[n/2,2n]$, then for some constant $c>0$,
\[
\frac{mp}{\log m} \geq c\frac{\sqrt n}{(\log n)^{5/4}} =\omega(1).
\]
If $\G(m,p)$ has a cut-edge, then there exists a nonempty set $S$ of vertices of $\G(m,p)$ with $|S|\leq m/2$ such that exactly one edge joins $S$ to its complement. 
For a fixed set $S$ of size $k$, the number of crossing edges has a binomial distribution $\mathrm{Bin}(k(m-k),p)$.
The probability that there is exactly one crossing edge is 
$k(m-k)p(1-p)^{k(m-k)-1}$.
A union bound gives
\[
\Prob(\G(m,p)\text{ has a cut-edge})\leq \sum_{k=1}^{m/2} \binom mk k(m-k)p (1-p)^{k(m-k)-1}.
\]
For $1\leq k\leq \frac{m}{2}$, we have $k(m-k)\geq \frac{km}{2}$
and hence
$(1-p)^{k(m-k)-1}\leq e^p e^{-kmp/2} \leq  e e^{-kmp/2}$.
Note that $\binom{m}{k} \leq \frac{m^k}{k!}$. 
Set $x=me^{-mp/2}$, it follows that 
\[
\Prob(\G(m,p)\text{ has a cut-edge})\leq
emp \sum_{k\geq1} \frac{k}{k!}\left(me^{-mp/2}\right)^k 
= em^2pe^{-mp/2}e^{x}=o(1).
\]
The last two equalities hold because $\sum_{k\geq1}\frac{k}{k!}x^k=xe^x$ and  $mp/\log m\to\infty$ implies that
$m^2p\,e^{-mp/2}=o(1)$ and $x=o(1)$.
\end{proof}

\subparagraph{Proof of Lemma~\ref{lem:maximal_edge_exist_week}.}\label{app:max_edge_strong}

We proceed to prove  that $\X(m,p)$ has edges that are maximal in the larger complex $\VR_1(n,r)$. 

\ExistMaxEdgeWeek*

In order to show this lemma, we first need some estimates that are stated in the upcoming lemmas. Recall that for any $x, y\in (\mathbb{T}^d,\rho)$, the pair $(x,y)$ forms an edge with probability 
$\phi_r(x,y)=\min\{1, \frac{r}{2 \rho(x,y)}\}$.

\begin{lemma}\label{lem:common-neighbor-estimate}
Let $B=\{w \in \mathbb{T}^d \mid \rho(0,w) \geq 1/4\}$ and $q_r(w) = \int_{\mathbb{T}^d} \phi_r(0,z) \phi_r(w,z)dz$.
Then there exists a constant $K_d>0$ such that 
$q_r(w) \leq K_d r^2$ for all $w \in B$.
\end{lemma}

\begin{proof}
  Note that $B$ is a compact symmetric subset of $\mathbb{T}^d \setminus \{0\}$ with $\mathrm{Vol}(B) > 0$.
  Recall that $g(w) = \frac{1}{2\rho(0,w)}$ is integrable 
  %$\|g\|_1 \le \|g\|_{3/2} < \infty$ 
  for $d \ge 2$ and $\phi_r(x,y) \le r g(y-x)$.

 Whenever $\rho(x,y) \ge 1/4$, the triangle inequality implies $\max\{\rho(x,z), \rho(y,z)\} \ge 1/8$ for every $z \in \mathbb{T}^d$. 
 Then at least one of $\phi_r(x,z)$ and $\phi_r(y,z)$ is at most $4r$. 
 Consequently,
\begin{equation}\label{eq:separated_pair_simple}
  \phi_r(x,z)\phi_r(y,z)
  \le 4r\bigl(\phi_r(x,z) + \phi_r(y,z)\bigr)
  \le 4r^2\bigl(g(z-x) + g(z-y)\bigr).
\end{equation}
Integrating~\eqref{eq:separated_pair_simple} over $z \in \mathbb{T}^d$ shows that for every $w \in B$,
\[
  q_r(w) = \int_{\mathbb{T}^d} \phi_r(0,z)\phi_r(w,z)\,dz \le 8r^2 \int_{\mathbb{T}^d}g(w)dw= K_d r^2,
\]
where $K_d=8\int_{\mathbb{T}^d}g(w)dw$ is a finite constant depending only on $d$.
\end{proof}

\begin{lemma} \label{lem:overlap_estimte_nt}
    Let $B=\{w \in \mathbb{T}^d|\ \rho(0,w) \geq 1/4\}$.
    For any $x,y \in \mathbb{T}^d$, define
        \[
        \alpha(x,y) = \int_{\mathbb{T}^d} \phi_r(0,z)\phi_r(x,z)\phi_r(y,z) dz,
        \]
    and, for any $x,y,u,v \in \mathbb{T}^d$ satisfying $x-y \in B$ and $u-v \in B$ define
        \[
        \beta(x,y,u,v) = \int_{\mathbb{T}^d}\phi_r(x,z)\phi_r(y,z)\phi_r(u,z)\phi_r(v,z)dz.
        \]
    If $r = O\left( \sqrt{\frac{\log n}{n}}\right)$, then $n \alpha(x,y)=o(1)$ and $n\beta(x,y,u,v)=o(1)$ uniformly on $B$. 
\end{lemma}

\begin{proof}Let $x,y \in \mathbb{T}^d$ such that $x-y \in B$. Assume that $y=0$ by translation invariance.
By Equation~\eqref{eq:separated_pair_simple} with $(0,x)$, we have 
\[
  \alpha(x,y)
  \le 4r \int_{\mathbb{T}^d} \bigl(\phi_r(0,z) + \phi_r(x,z)\bigr)\phi_r(y,z)\,dz
  \le 8r \int_{\mathbb{T}^d} \phi_r(0,z)^2\,dz.
\]
Because $\phi_r(x,y) \le r g(y-x)$ where 
$g(w) = \frac{1}{2\rho(0,w)}$, 
we have $\phi_r(0,z)^2 \le \phi_r(0,z)^{\frac32} \le r^{\frac32} g(z)^{\frac32}$.
This implies the bound 
\[
  \alpha(x,y) \le 8r^{\frac52}  \int_{\mathbb{T}^d}g(z)^{\frac32}\,dz=O(r^{\frac52}).
\]
Now if $r = O\left( \sqrt{\frac{\log n}{n}}\right)$, then 
$n \alpha(x,y) = O(n r^{\frac52}) = O\bigl(\frac{n^{\frac14}}{(\log n)^{\frac54}}\bigr) = o(1)$ uniformly on $B^2$.

Next, let $x,y,u,v \in \mathbb{T}^d$ satisfy $x-y \in B$ and $u-v \in B$.
Whenever $x-y \in B$ and $u-v \in B$, we have $\phi_r(x,z)\phi_r(y,z) \le 4r$.
It follows that
$\alpha(x,y,u,v) \le 4r\, q_r(v-u) \le 4 K_d r^3$, where $K_d$ is the constant in Lemma~\ref{lem:common-neighbor-estimate}.
Therefore, $n t\beta(x,y,u,v) = O(n r^3) = O\bigl(n^{-\frac12}(\log n)^{\frac32}\bigr) = o(1)$ uniformly on $B^4$.
\end{proof}

\begin{proof}[Proof of Lemma~\ref{lem:maximal_edge_exist_week}]
    Let $Z$ count the number of edges $(x,y)$ in $\G(m,p)$ that are maximal in $\VR_1(n,r)$.
    We restrict our count to edges with displacements in the compact set 
    $B = \{w \in \mathbb{T}^d : \rho(0,w) \ge 1/4\}$ to avoid the singularity at the origin.
    Let $Z_B$ count the number of edges $(x,y)$ in $\G(m,p)$ that are maximal in $\VR_1(n,r)$ and satisfy $w:=x-y \in B$. 
    Clearly $Z \geq Z_B$. By Lemma~\ref{lem:common-neighbor-estimate}, there exists a constant $K_d>0$ such that 
    $q_r(w) \leq K_d r^2$ for all $w \in B$.

    Now, set $\epsilon_d=K_d^{-1/2}$ and suppose that $\frac{1}{n^{1/2}(\log n)^{1/4}} < r \le \epsilon_d\sqrt{\frac{\log n}{n}}$.
    Note that a point $z \in \mathbb{T}^d$ is a common neighbor of $x$ and $y$ with probability $q_r(w)$.
    The set of common neighbors of $x$ and $y$ in $\mathcal{P}_n$ form a Poisson point process with intensity $nq_r(w)$.
    Hence, $(x,y)$ has no common neighbors with probability $e^{-nq_r(w)}$.
    By   Lemma~\ref{lem:campbell-mecke},
        \begin{align*} \label{al:exp_Z_3_Cond}
         \Exp(Z_B)= \frac{n^2}{2} \int_{B} pe^{-nq_r(w)}dw \geq \frac{n^2p}{2} \int_{B} e^{-nK_dr^2}dw = \frac{n^2p}{2} e^{-nK_dr^2} \mathrm{Vol}(B).
    \end{align*}
    Because
    $
    p = \min\left \{1, \frac{r}{\sqrt{d}}\right\} \geq  \frac{1}{\sqrt{d}\,n^{\frac12}(\log n)^{\frac14}}
    $
    and $K_d n r^2 \le K_d \epsilon_d^2 \log n = \log n$, we have
    \[
    \Exp(Z_B) \geq \frac{n^{\frac{1}{2}}}{2 \sqrt{d} (\log n)^{\frac{1}{4}}} \text{Vol}(B)=\omega(1).
    \]

    It remains to show that $Z_B>0$ with high probability.
    To see this, we decompose the second moment as $\Exp(Z_B^2) = M_2 + M_1 + M_0$, where $M_j$ denotes the contribution from pairs of candidate edges sharing exactly $j$ vertices. 

    \noindent
    \textbf{Case j=2.} The two candidate edges coincide, which directly yields $M_2=\Exp(Z_B)$. 
    
    \noindent
    \textbf{Case j=1.} Suppose that two edges $(0,x)$ and $(0,y)$ overlap at one vertex with $x,y \in B$.
    These two edges are maximal in $\VR_1(n,r)$ with probability $1-\phi_r(x,y)$.
    Because the set of common neighbors form a Poisson point process, these two edges have no common neighbors with probability $e^{-(q_r(x)+q_r(y)-\alpha(x,y))}$.
    By Lemma~\ref{lem:campbell-mecke}~\eqref{eq:campbell-second}, we have
    \[
      M_1=n^3p^2 \int_{B^2}(1-\phi_r(x, y)) e^{-n(q_r(x)+q_r(y) - \alpha(x,y))} dx\, dy.
    \]
    Now, Lemma \ref{lem:overlap_estimte_nt} states that $n\alpha(x,y) = o(1)$ uniformly on $B^2$. 
    We also bound $1-\phi_r(x, y) \leq 1$. 
    An application of Fubini's theorem yields 
    \begin{align*}% \label{al:cov_M1}
    M_1 \leq (1+o(1)) n^3 p^2 \left( \int_B e^{-nq_r(x)} dx\right)^2 
        = (1+o(1)) \frac{4\Exp(Z_B)^2}{n} 
        = O\left( \frac{\Exp(Z_B)^2}{n} \right).
    \end{align*}

    \noindent
    \textbf{Case j=0.} Let $(x,y)$ and $(u,v)$ be two distinct edges. 
    By a similar argument, they share no common neighbors with probability 
    $e^{-(q_r(x-y)+q_r(u-v)-\beta(x,y,u,v))}$.
    Therefore 
    \[
      M_0=\frac{n^4}{4} \int_{x-y \in B,\ u-v\in B}p^2 e^{-(q_r(x-y)+q_r(u-v)-\beta(x,y,u,v))}dx\, dy\, du\, dv.
    \]
    Lemma \ref{lem:overlap_estimte_nt} gives $n\beta(x,y,u,v)=o(1)$ uniformly on $B^4$. 
    Factoring the integrals yields
    \begin{align*}%\label{al:cov_M0}
    M_o \leq (1+o(1))\frac{n^4p^2}{4} \left( \int_B e^{-nq_r(w)} dw\right)^2 = (1+o(1)) \Exp(Z_B)^2.
    \end{align*}
    With all these bounds in hand, the variance is 
    $\Var(Z_B)=\Exp(Z_B)+O\left( \frac{\Exp(Z_B)^2}{n} \right)+o(1)\Exp(Z_B)^2$.
    Because $\Exp(Z_B)=\omega(1)$, the second moment method~\cite[Lemma~20.4]{frieze_2016_introduction} implies 
    \[
    \Prob(Z_B =0) \leq\frac{\Var(Z_B)}{\Exp(Z_B)^2} = \frac{1}{\Exp(Z_B)} + O\left( \frac{1}{n}\right) +o(1)= o(1).
    \]
    Hence $Z_B>0$ with high probability, and so $\X(m,p)$ contains an edge that is maximal in $\VR_1(n,r)$ with high probability.
\end{proof}

\section{Complement proof of the maximal persistence}\label{app:max_pers_compl}
We complete the proof that is missing in Section~\ref{sec:max_pers}.

\LemGeomShortPers*

\begin{proof}
Let $v_d$ be the volume of the Euclidean unit ball in $\mathbb R^d$.
We choose $K_1>0$ so that $\theta:=K_1v_d<1$.
Set $s=\left(\frac{K_1}{n}\right)^{1/d}$.
Again, we choose $K_2>\frac{1}{|\log\theta|}$.
Now define $\ell:=\lfloor K_2\log n\rfloor$.
For all sufficiently large $n$, we have $\ell\geq 1$ and $s<\frac{1}{2}$.

Let $P_n$ be the number of ordered simple paths with $\ell$ edges in
$\VR_0(n,s)$.
Thus, $P_n$ counts ordered tuples 
$\mathbf x=(x_0,\ldots,x_{\ell})$
of vertices of $\VR_0(n,s$).
By Lemma~\ref{lem:campbell-mecke} (ordered) we have 
\[
\begin{aligned}
\Exp(P_n)
= n^{\ell+1} \int_{(\mathbb T^d)^{\ell +1}}
\prod_{i=1}^{\ell}
\mathbf 1\bigl\{\rho(x_{i-1},x_i)\leq s\bigr\}
\,d\mathbf x=n^{\ell+1}(v_ds^d)^{\ell}
=
n(K_1v_d)^{\ell}=
n\theta^{\ell}.
\end{aligned}
\]
(Recall that $\rho$ is the toroidal metric on $\mathbb{T}^d$.)
Since $ \ell \geq K_2\log n-1$, we obtain
$\Exp(P_n) \leq \theta^{-1}n^{1-K_2|\log\theta|} = o(1)$.
Therefore,  Markov's inequality~\cite[Lemma~20.1]{frieze_2016_introduction} gives $\Prob(P_n>0)=o(1)$.
Hence, $\Prob(P_n=0) \to 1$ and $\VR_0(n,s)$ has no paths with $\ell$ edges with high probability.

Since $\VR_0(n,r)\subseteq \VR_0(n,s)$,
the graph $\VR_0(n,r)$ has no simple path with $\ell$ edges.
Hence, every connected component of $\VR_0(n,r)$ has graph diameter at most $\ell-1$.

Let $0<r\leq s$. We claim that the map
$H_1(\VR_0(n,r)) \longrightarrow H_1(\VR_0(n,\ell r))$
is zero.
We first show that every connected component of $\VR_0(n,r)$ is a simplex in $\VR_0(n,r)$.
Let $C$ be a connected component of $\VR_0(n,r)$.
For every $x,y \in C$, a shortest path from $x$ to $y$ has at most $\ell-1$ edges.
Then $\rho(x,y) \leq (\ell-1)r \leq \ell r$.
Thus, every pair of vertices in $C$ is joined by an edge in $\VR_0(n,\ell r)$.
Therefore, the vertices of $C$ span a simplex in $\VR_0(n,\ell r)$.
This implies that every component of $\VR_0(n,r)$ is contracted to a simplex by the inclusion into $\VR_0(n,\ell r)$.

Now, let $\gamma \in H_1(\VR_0(n,r))$.
The cycle $\gamma$ is supported in one of the connected components of $\VR_0(n,r)$. 
The cycle $\gamma$ lies in some connected component which is also a simplex of $\VR_0(n,\ell r)$.
Then $\gamma$ is a boundary in $\VR_0(n,\ell r)$.
This proves the claim.
Since $\ell \leq K_2 \log n$, it follow that $H_1(\VR_0(n,r)) \longrightarrow H_1(\VR_0(n,rK_2\log n))$ is also zero for every $r<s$.
\end{proof}

\MaxEdgePers*
\begin{proof}

The proof  follows the same argument as the Lemma~\ref{lem:maximal_edge_exist_week} except that it is in two scales. 
We make the proof shorter here. 
To avoid singularities near the origin, we restrict our counting to the compact symmetric set 
$B = \{w \in \mathbb{T}^d : \rho(0,w) \ge 1/4\}$.
Let $Z_B(r,s)$ be the number of persistence-maximal edges $(x,y)$ such that $x-y \in B$. 
Clearly, $Z(r,s) \ge Z_B(r,s)$.

Let $x, y \in \mathbb{T}^d$ and set $w=x-y$.
The pair $(x,y)$ is maximal edge in $\VR_1(n,s)$  with probability $e^{-nq_s(w)}$.
Then Lemma~\ref{lem:campbell-mecke} yields 
\[
\mu=\Exp(Z_B(r,s)) = \frac{n^2}{2} \int_B \phi_r(0,w) e^{-nq_s(w)}dw=\Theta( n^2r).
\]
The last equality holds because $\phi_r(0,w) = \Theta(r)$, $q_s(w) = O(s^2)$ for $d\geq 2$, and $s=O(n^{-1/2})$. 
Since $r=\omega(n^{-1})$, it holds that $\mu =\Theta( n^2r)=\omega(n)$.

Now, write $\Exp(Z_B(r,s)^2) = M_0 + M_1 +M_2$, where $M_j$ denotes the contribution from pairs of edges that share $j$ vertices.  
Clearly $M_2 = \mu$.
By   Lemma~\ref{lem:campbell-mecke} and the overlap estimate in Lemma~\ref{lem:overlap_estimte_nt}, we obtain
$M_1\leq(1+o(1))\frac{4\mu^2}{n}$ and
$M_0\leq(1+o(1))\mu^2$, and thus 
\[
\frac{\Var(Z_B(r,s))}{\mu ^2} \leq  o(1)+ O\left( \frac{1}{n}\right)+ \frac{1}{\mu}=o(1).
\]
Then $Z_B(r,s)=(1+o(1))\,\Exp(Z_B(r,s))$ with high probability.
Therefore, $Z_B(r,s)=\Theta(n^2 r)$ with high probability. 
Hence, the result follows from $Z(r,s) \ge Z_B(r,s)$.
\end{proof}

\UnifVanish*
\begin{proof}
First, we establish the uniform vanishing for early scales $r \le a_n$. 
Recall that $f_2$ denotes the number of triangles in $\VR_1(n,r)$.
By the triangle-count estimate (Lemma~\ref{lem:num_tri_concent}), for $r=a_n$ we have 
$\Exp(f_2) = O(n^3a_n^3)$. 
Since $a_n = o(n^{-1})$, this gives $\Exp(f_2) = o(1)$.
Let $Z_{\ell,r}$ be the number of induced cycles of length $\ell\ge4$.
By linearity of expectation and Lemma~\ref{lem:induced_cycle_count}, we have 
$\Exp ( \sum_{\ell\ge4}Z_{\ell,a_n}) = O((na_n)^4) = o(1)$.
By Markov's inequality~\cite[Lemma~20.1]{frieze_2016_introduction}, with high probability $\VR_1(n,a_n)$ contains neither triangles nor induced cycles of length at least four.
Thus, with high probability $\VR_1(n,a_n)$ is a forest. 
Any subcomplex of a forest is a forest, so with high probability $H_1(\VR_1(n,r))=0$ simultaneously for all $r \le a_n$.

Next, we establish the uniform vanishing for late scales $r \ge b_n$.
Since $c>\sqrt{2d}>\sqrt{3d/2}$, Theorem~\ref{thm:nonvanish_to_vanish_upperside} implies $H_1(\VR_1(n,b_n))=0$ with high probability.
We show that this vanishing extends to all larger $r \geq b_n$.
Let $m=|\mathcal{P}_n|$ and set $p_* = b_n/\sqrt{d}$.
By the coupling from Lemma~\ref{lem:coupling_pert_erdos}, for every $r \geq b_n$ we have 
$\G(m, p_*)\subseteq \VR^{(1)}_1(n,b_n) \subseteq \VR^{(1)}_1(n,r)$.
The probability that there exists an edge with no common neighbor in $\G(m,p_*)$ is at most
\[
\binom{m}{2}(1-p_*^2)^{m-2} \leq m^2 e^{-(m-2)p_*^2} = n^{2 -\frac{c^2}{d}+o(1)} = o(1).
\]
The last estimate holds because $p_*^2 =\frac{c^2}{d}\frac{\log n}{n}$ and $c > \sqrt{2d}$.
Hence, with high probability, every edge of $\VR^{(1)}_1(n,r)$ has a common neighbor in $\G(m, p_*)$ for all $r \geq  b_n$. 
By Lemma~\ref{lem:alg_subgroup_hom_reduct}, the inclusion induces a surjective homomorphism $H_1(\VR_1(n,b_n)) \rightarrow H_1(\VR_1(n,r))$.
Since $H_1(\VR_1(n,b_n))=0$, it follows that with high probability $H_1(\VR_1(n,r))=0$ simultaneously for all $r\geq b_n$.
\end{proof}

\end{document}